\documentclass[12pt,reqno]{amsart}

\usepackage[all,cmtip]{xy}
\usepackage{tikz-cd}
\usepackage{enumitem}
\usepackage{parskip}
\usepackage{nicematrix}
\usepackage{amsmath}
\usepackage{amssymb}
\usepackage{mathtools}
\usepackage{hyperref}
\usepackage[capitalise]{cleveref}
\numberwithin{equation}{section}

\newtheorem{theorem}{Theorem}[section]
\newtheorem{corollary}[theorem]{Corollary}
\newtheorem{lemma}[theorem]{Lemma}
\newtheorem{proposition}[theorem]{Proposition}

\theoremstyle{definition}

\newtheorem{remark}[theorem]{Remark}

\newcommand{\GmodX}[3]{#1 \backslash\mkern-6mu\backslash #2^{ss}_{#1}(#3)}

\begin{document}	
	\title{Projective normality of GIT quotients of minimal Schubert varieties in $G_{3,n}$}	
	\author{Arkadev Ghosh }
	\address{Indian Institute of Technology, Delhi, Hauz Khas, New Delhi, India, 110016.}
	\email{arkadevghosh198@gmail.com}	
	\maketitle 		
	\begin{abstract}Let $G=PSL(n,\mathbb{C})$, and let $T$ be a maximal torus of $G$. Let $G_{3,n}$ denote the Grassmannian parametrizing $3$-dimensional subspaces of $\mathbb{C}^n$. Let $\mathcal{L}(\omega_{3})$ denote the very ample line bundle associated to the Pl\"ucker embedding $G_{3,n}\hookrightarrow \mathbb{P}(\wedge^{3}\mathbb{C}^{n})$. In \cite{sskannan}, it is proved that there exists a unique minimal dimensional Schubert variety $X(w_{3,n})$ in $G_{3,n}$ admitting semistable points with respect to the $T$-linearized line bundle $\mathcal{L}(n\omega_{3})$. We prove that the GIT quotient $\GmodX{T}{X(w_{3,n})}{\mathcal{L}(n\omega_{3})}$
		is projectively normal with respect to the descended line bundle when $(n,3)=1$. We also show that if $(n,3)\neq 1$, then the corresponding GIT quotient with respect to the smallest power of $\mathcal{L}(\omega_{3})$ descending to the quotient is a point. Further, we describe the semistable locus in $X(w_{3,n})$.
	\end{abstract}		
	\section{Introduction}
Geometric Invariant Theory (GIT) quotients of flag varieties and Schubert varieties by torus actions have been extensively studied because of their rich interactions with algebraic geometry, representation theory, combinatorics, and invariant theory. 

Let $G=PSL(n,\mathbb{C})$. Let $T$ be a maximal torus of $G$ and $B$ be a Borel subgroup of $G$ containing $T$.
Let $W=N_{G}(T)/T$ denote the Weyl group of $G$ with respect to $T$. The set of roots of $G$ with respect to $T$ will be denoted by $R$. Let $R^{+}\subseteq R$ be the set of positive roots with respect to $(B,T)$. Let $S=\{\alpha_{1},\ldots,\alpha_{n-1}\}\subseteq R^{+}$ be the set of simple roots of $G$ with respect to $B$. Let $\omega_{r}$ denote the fundamental weight corresponding to $\alpha_{r}$. For $1\leq r\leq n-1$, let $P_{S\setminus\{\alpha_{r}\}}$ be the maximal parabolic subgroup of $G$ containing $B$ associated to $S\setminus\{\alpha_{r}\}$. Then the Grassmannian $G_{r,n}$ is identified with the homogeneous space $G/P_{S\setminus\{\alpha_{r}\}}$.

In \cite{HK}, Hausmann and Knutson identified the GIT quotient of Grassmannian $G_{2,n}$ by $T$ with the moduli space of polygons in $\mathbb{R}^{3}$. They also showed that the GIT quotient of $G_{2,n}$ by $T$ can be realized as the GIT quotient of the $n$-fold product of projective lines by the diagonal action of $PSL(2,\mathbb{C})$. More generally, the Gel'fand-MacPherson correspondence identifies the GIT quotient of $G_{r,n}$ by $T$ with the GIT quotient of $(\mathbb{P}^{r-1})^{n}$ by the diagonal action of $PSL(r,\mathbb{C})$.

The Grassmannian $G_{r,n}$ parametrizes $r$-dimensional subspaces of $\mathbb{C}^n$. Let $\mathcal{L}(\omega_{r})$ be the very ample line bundle on $G/P_{S\setminus\{\alpha_{r}\}}$ associated to the fundamental weight $\omega_{r}$. By the identification of $G/P_{S\setminus\{\alpha_{r}\}}$ with $G_{r,n}$, $\mathcal{L}(\omega_{r})$ corresponds to the ample line bundle on $G_{r,n}$ given by the Pl\"ucker embedding.
 Schubert varieties $X(w)$ in $G_{r,n}$ are $T$-stable and so it is a natural question to study the GIT quotient $\GmodX{T}{X(w)}{\mathcal{L}(\omega_{r})}$.

The question of projective normality of the GIT quotient $\GmodX{T}{(G_{r,n})}{\mathcal{L}}$ for suitable $T$-linearized ample line bundle $\mathcal{L}$ on $G_{r,n}$
arises naturally in the study of the moduli space of $n$ ordered points on $\mathbb{P}^{r-1}$ up to projective equivalence. The classical case $r=2$ goes back to Kempe \cite{Kempe}. The projective normality of the GIT quotient of $G_{2,n}$ by $T$ has been studied using standard monomial theory (see \cite{Torus quptient I}), Young tableaux (see \cite{KB}), and graph theoretic methods (see \cite{APJ}). A presentation of the invariant ring was obtained in \cite{Vakil 1} and \cite{Vakil 2}.

For $r\geq 3$, the problem remains open in general. The case $(r,n)=(3,7)$ was settled in~\cite{DKK} via an explicit computation of the Hilbert basis of a suitable polytope.

In \cite{sskannan}, Kannan and Sardar proved that there exists a unique minimal dimensional Schubert variety $X(w_{r,n})$ in $G_{r,n}$ admitting semistable points with respect to the $T$-linearized line bundle $\mathcal{L}(n\omega_{r})$, and gave a combinatorial description of the Weyl group element $w_{r,n}$. In \cite{KP}, Kannan and Pattanayak extended these results to simple algebraic groups of types $B$, $C$ and $D$. 

An important step towards understanding the GIT quotient of $G_{r,n}$ by $T$ is the study of the GIT quotient of the unique minimal dimensional Schubert variety $X(w_{r,n})$ in $G_{r,n}$. In \cite{KB}, Bakshi, Kannan, and Subrahmanyam proved that $\GmodX{T}{X(w_{r,n})}{\mathcal{L}(n\omega_{r})}$ is smooth when $(r,n)=1$. They also proved that $\GmodX{T}{X(w_{3,7})}{\mathcal{L}(7\omega_{3})}$ is projectively normal with respect to the descended line bundle and described the quotient as a rational normal scroll.

The main goal of this article is to establish the projective normality of the GIT quotient of the minimal dimensional Schubert variety $X(w_{3,n})$ in $G_{3,n}$ admitting semistable points for the action of $T$. 

From \cite[Theorem 3.10, p. 764]{Kumar}, $m=\frac{n}{(n,3)}$ is the smallest positive integer such that the line bundle $\mathcal{L}(m\omega_{3})$ descends to the GIT quotient of $X(w_{3,n})$ by $T$. We prove the following:
\begin{theorem} 
	\begin{enumerate}[label=(\alph*)]
		\item Assume that $(n,3)=1$. Then  $\GmodX{T}{X(w_{3,n})}{\mathcal{L}(n\omega_{3})}$ is projectively normal with respect to the very ample descended line bundle $($see \cref{main result 1}, \cref{main result 2}$)$.
		\item Assume that $(n,3)\neq 1$. Then  $\GmodX{T}{X(w_{3,n})}{\mathcal{L}(\frac{n}{(n,3)}\omega_{3})}$ is a point $($see \cref{main result 3}$)$.
	\end{enumerate}
\end{theorem}
The approach here is to identify the ring of $T$-invariant global sections on $X(w_{3,n})$ with a graded subring $R$ of the polynomial ring $\mathbb{C}[C(w_{3,n})]$ by restricting invariant sections to the open Schubert cell $C(w_{3,n})$. We associate to $R$ a graded submonoid $\mathcal{M}$ of $M(n,3)$ determined by the exponents of monomials appearing in the expression of the restriction of these invariant sections. The projective normality is established by proving that $R$ is generated by its degree one component, which in turn follows from the fact that the monoid $\mathcal{M}$ is generated by its first graded component $\mathcal{M}_{1}$. 

Further, using the combinatorial description of $\mathcal{M}_{1}$ and the invariant sections, we describe the semistable locus as a union of non vanishing loci of certain Pl\"ucker coordinates. (see \cref{section 3:semistable locus,section 4:semistable locus}).
\begin{subsection}{Organization}
This paper is organized into the following sections. In section \ref{Section 2:notations}, we recall some notations and preliminaries on algebraic groups, Geometric Invariant Theory, and projective normality. In section \ref{Section 3} and section \ref{Section 4}, we prove the projective normality of the quotient for cases $n\equiv 1 \pmod{3}$ and $n\equiv 2 \pmod{3}$, respectively. In section \ref{Section 5}, we prove that the quotient is a point when $(n,3)\neq 1$. 
\end{subsection}
\begin{section}{Notations and Preliminaries}\label{Section 2:notations}	In this section, we set up some notations and preliminaries. Let $G$, $B$, $T$, $R$, $S$ and $W$ be as in the introduction. We refer to \cite{BK05}, \cite{Hum1}, \cite{Hum2}, and \cite{Jan} for preliminaries and notation for algebraic groups and Lie algebras. We refer to \cite{GIT}, and \cite{NEWSTEAD} for preliminaries and notations for Geometric Invariant Theory.\\
Let $\mathfrak{g}$ be the Lie algebra of $G$. Let $\mathfrak{b}\subseteq\mathfrak{g}$ and $\mathfrak{h}\subseteq\mathfrak{b}$ be the Lie algebras of $B$ and $T$ respectively.\\
Let $\hat{G}=SL(n,\mathbb{C})$ and $\pi:\hat{G}\longrightarrow G$ be the simply connected covering of $G$. Let $\hat{T}=\pi^{-1}(T)$ and $\hat{B}=\pi^{-1}(B)$.
	
For a subset $I$ of $S$, we denote the parabolic subgroup of $G$ generated by $B$ and $\{n_{\alpha}:\alpha\in I\}$ by $P_{I}$, where $n_{\alpha}$ is a representative of $s_{\alpha}$ in $N_{G}(T)$. Note that every standard parabolic subgroup of $G$ containing $B$ is of the form $P_{I}$ for some $I\subseteq S$. Let $W_{I}$ be the subgroup of $W$ generated by $\{s_{\alpha}:\alpha\in I\}$. The simple reflection in $W$ corresponding to $\alpha_{i}$ is denoted by $s_{i}$. We note that $W_{I}$ is the Weyl group of $P_{I}$.
	
For $I\subseteq S$, $W^{I}=\{w\in W:w(\alpha)\in R^{+} \text{ for all }\alpha\in I\}$ is the set of minimal length coset representatives of the elements of $W/W_{I}$. Further, there is a natural order on $W^{I}$, namely the restriction of the Bruhat order on $W$. For $w\in W$, we define $R^{+}(w^{-1})=\{\beta\in R^{+}:w^{-1}(\beta)\in R^{-}\}$.\\
Let $I(r,n)=\{(a_{1},a_{2},\ldots,a_{r})\in\mathbb{N}^{r}:1\leq a_{1}<a_{2}<\cdots <a_{r}\leq n\}$. There is a natural order on $I(r,n)$, given by $(a_{1},a_{2},\ldots,a_{r})\leq (b_{1},b_{2},\ldots,b_{r})$ if and only if $a_{i}\leq b_{i}$ for all $1\leq i\leq r$. There is an order preserving identification of $W^{S\setminus\{\alpha_{r}\}}$ with $I(r,n)$, and the correspondence is given by $w\in W^{S\setminus\{\alpha_{r}\}}$ mapping to $(w(1),w(2),\ldots,w(r))$.\\
For $w\in W^{S\setminus\{\alpha_r\}}$, we use the notation $p_{w}$ and $p_{w(1),w(2),\ldots,w(r)}$ interchangeably to denote the Pl\"ucker coordinate corresponding to $w$.
For notation and results on standard monomial theory, we refer to \cite{Seshadri}.
	
Let $X(T)$ (respectively, $Y(T))$ denote the group of all characters (respectively, one-parameter subgroups) of $T$. Let $E_{1}:=\ X(T)\otimes \mathbb{R}$, and $E_{2}:=\ Y(T)\otimes \mathbb{R}$.\\
Let $\langle.,.\rangle :\ E_{1}\times E_{2}\longrightarrow\mathbb{R}$ be the canonical non-degenerate bilinear pairing. For every $1\leq j\leq n-1$, there exists $\lambda_{j}\in Y(T)$ such that $\langle\alpha_{i},\lambda_{j}\rangle=\delta_{i,j}$ for all $1\leq i\leq n-1$. 
	
We have $X(T)\otimes \mathbb{R}=Hom_{\mathbb{R}}(\mathfrak{h}_{\mathbb{R}},\mathbb{R})$, the dual of the real form of $\mathfrak{h}$. The positive definite $W$ - invariant form on $Hom_{\mathbb{R}}(\mathfrak{h}_{\mathbb{R}},\mathbb{R})$ induced by the Killing form on $\mathfrak{g}$ is denoted by $(-,-)$. For any $\mu\in X(T)\otimes\mathbb{R}$ and $\alpha\in R$, denote 
\begin{align*}
		\langle \mu,\alpha\rangle=\frac{2(\mu,\alpha)}{(\alpha,\alpha)}.
\end{align*}
Let $\{\omega_{i}:1\leq i\leq n-1\}\subseteq E_{1}$ be the set of fundamental weights, i.e. $\langle\omega_{i},\alpha_{j}\rangle=\delta_{i,j}$ for all $1\leq i,j\leq n-1$.
	
For every $\beta\in R$, let $u_{\beta}:\mathbb{C}\longrightarrow U_{\beta}$ be the isomorphism such that $tu_{\beta}(a)t^{-1}=u_{\beta}(\beta(t)a)$, for all $t\in T$, $a\in \mathbb{C}$.
	
Now we recall the definition of semistable point from \cite{GIT}(also see \cite{NEWSTEAD}).
	
Let $H$ be a reductive algebraic group acting morphically on a projective variety $X$. Let $\mathcal{L}$ be a $H$-linearized very ample line bundle on $X$.
\begin{enumerate}
		\item The set of semistable points  is defined as
\begin{align*}
			X^{ss}_{H}(\mathcal{L}):=\{x\in X:\exists\  s\in H^{0}(X,\mathcal{L}^{\otimes m})^{H} \text{ for some $m\in\mathbb{N}$ such that } s(x)\neq 0\}.
\end{align*}
		\item  The set of stable points is defined as
\begin{align*}
			X^{s}_{H}(\mathcal{L}):=\{&x\in 	X^{ss}_{H}(\mathcal{L}): \text{the orbit $H\cdot x$ is closed in 	$X^{ss}_{H}(\mathcal{L})$ and the stabilizer $H_{x}$}\\&  \text{of $x$ in $H$ is finite}\}.
\end{align*}
\end{enumerate}
The GIT quotient $\GmodX{H}{(X)}{\mathcal{L}}$ is defined to be $\mathrm{Proj}(R)$, where $R=\oplus_{d=0}^{\infty}H^{0}(X,\mathcal{L}^{\otimes d})^{H}$.

Now we recall the definition of projective normality of a projective variety. A projective variety $X\subseteq \mathbb{P}^{n}$
is said to be projectively normal if the affine cone $\hat{X}$ over $X$ is normal at
its vertex. 

A polarized variety $(X,\mathcal{L})$ where $\mathcal{L}$ is a very ample line bundle is projectively
normal if its homogeneous coordinate ring $\oplus_{d=0}^{\infty}H^{0}(X,\mathcal{L}^{\otimes d})$ is integrally closed and it
is generated as a $\mathbb{C}$-algebra by $H^{0}(X,\mathcal{L})$ (see \cite[Exercise 5.14, Chapter II]{Har}). 
\subsection{Restriction of invariant sections to the open Schubert cell} Fix a total ordering on $R^{+}(w_{3,n}^{-1})$. Let $U_{w_{3,n}}:=\prod_{\beta\in R^{+}(w_{3,n}^{-1}) }U_{\beta}$, where the product is taken with respect to the fixed ordering.

From \cite{sskannan}, we have  $u_{\beta}(a)u_{\gamma}(b)=u_{\gamma}(b)u_{\beta}(a)$ for all $\beta,\gamma\in R^{+}(w_{3,n}^{-1})$ and $a,b\in\mathbb{C}$.
	
Let $X_{\beta}$ be the coordinate function on $U_{w_{3,n}}$ corresponding to $\beta\in R^{+}(w_{3,n}^{-1})$. That is $X_{\beta}(\prod_{\gamma\in R^{+}(w_{3,n}^{-1})}u_{\gamma}(a_{\gamma}))=a_{\beta}$, where $a_{\gamma}\in\mathbb{C}$, for every $\gamma\in R^{+}(w_{3,n}^{-1})$. Then the coordinate ring $\mathbb{C}[U_{w_{3,n}}]$ of $U_{w_{3,n}}$ is the polynomial ring $\mathbb{C}[X_{\beta}:\beta\in R^{+}(w_{3,n}^{-1})]$.

From \cite[Lemma 2.7]{sskannan}, the one line notation of $w_{3,n}$ is $(r_{1},r_{2},r_{3})$, where $r_{i}=\lceil \frac{in}{3}\rceil$ for $1\leq i\leq 3$.

The Schubert cell $C(w_{3,n})$ can be identified with the following set of matrices of $M_{n\times 3}(\mathbb{C})$ (see \cite[section 1.2.1]{Seshadri}).
\begin{equation}\label{eq 1.0}
	C(w_{3,n})=
	\left\{
	[a_{i,j}]\in M_{n\times 3}(\mathbb{C})\Bigg\vert
	\begin{matrix}
		(i)& a_{r_{j},k}=\delta_{j,k} &\text{ for $1\leq j\leq 3$
			and $1\leq k\leq 3$}\\ 
		(ii)& a_{i,j}=0 &\text{ for $1\leq j\leq 3$ and $r_{j}+1\leq i\leq n$} \\
	\end{matrix}
	\right\}
\end{equation}
Let $\psi:U_{w_{3,n}}\longrightarrow X(w_{3,n})$ 
be defined by $\psi(u)=uw_{3,n}P/P$ for all $u\in U_{w_{3,n}}$. Then $\psi$ is an isomorphism onto $U_{w_{3,n}}w_{3,n}P/P$. 

Consider the natural action of $T$ on $\mathbb{C}[U_{w_{3,n}}]$. Now,
identify $\mathbb{C}[U_{w_{3,n}}]$ with $\mathbb{C}[U_{w_{3,n}}]\otimes_{\mathbb{C}}\mathbb{C}$. Consider the action of $\hat{T}$ on $\mathbb{C}[U_{w_{3,n}}]\otimes_{\mathbb{C}}\mathbb{C}$ through the homomorphism $\pi:\hat{T}\longrightarrow T$ given by 
\begin{align}\label{eq 1.1.1}
	t\cdot (f\otimes c)=(\pi(t)\cdot f)\otimes-w_{3,n}(\omega_{3})(t)c
\end{align}
for all $t\in \hat{T}$, $f\in\mathbb{C}[U_{w_{3,n}}]$ and $c\in\mathbb{C}$.
For the natural action of $\hat{T}$ on $H^{0}(X(w_{3,n}),\mathcal{L}(\omega_{3}))$ and the twisted action of $\hat{T}$ on $\mathbb{C}[U_{w_{3,n}}]$ as in \cref{eq 1.1.1}, $$\psi^{*}:H^{0}(X(w_{3,n}),\mathcal{L}(\omega_{3}))\longrightarrow\mathbb{C}[U_{w_{3,n}}]$$ is a homomorphism of $\hat{T}$-modules.
\begin{lemma}\label{remark 1.2}Let $v\leq w_{3,n}$ in $W^{S\setminus\{\alpha_{3}\}}$. For the natural action of $\hat{T}$ on $\mathbb{C}[U_{w_{3,n}}]$, the weight of $\psi^{*}(p_{v})$ is $-v(\omega_{3})+w_{3,n}({\omega_{3}})$.
\end{lemma}
\begin{proof}
	The proof follows from the identification of $\mathbb{C}[U_{w_{3,n}}]$ with $\mathbb{C}[U_{w_{3,n}}]\otimes\mathbb{C}$ and \cref{eq 1.1.1}.
\end{proof}
\begin{corollary}\label{weight of res of invariant section}
Let $m\in\mathbb{N}$ be such that $m\omega_{3}$ lies in the root lattice. Then, for every $s\in H^{0}(X(w_{3,n}),\mathcal{L}(m\omega_{3}))^{T}$, the $T$-weight of $\psi^{*}(s)$ is $w_{3,n}(m\omega_{3})$.
\end{corollary}
\begin{proof}
	The proof follows from the $\hat{T}$-equivariance of $\psi^{*}$ and \cref{eq 1.1.1}.
\end{proof}
\end{section} 
\section{Projective normality for $n\equiv 1\pmod 3$}\label{Section 3} In this section, we prove the GIT quotient $\GmodX{T}{X(w_{3,n})}{\mathcal{L}(n\omega_{3})}$ is projectively normal with respect to the descent of the line bundle $\mathcal{L}(n\omega_{3})$, when $n\equiv 1 \pmod{3}$.

The case $n=7$ was previously treated in \cite[Theorem 4.1]{KB}. Fix $q\in\mathbb{N}$ with $q\geq 3$ and let $n=3q+1$. Let $G=PSL(n,\mathbb{C})$. From \cite[Lemma 2.7]{sskannan}, a reduced expression of $w_{3,n}$ is given by 
\begin{align}\label{section 2: eq 1.1}
	w_{3,n}=(s_{q}\cdots s_{1})(s_{2q}\cdots s_{2})(s_{3q}\cdots s_{3})
\end{align}
For simplicity of notation, we denote $w_{3,n}$ by $w$.
Define \begin{align*}
	C_{1}:&=\{1,2,\ldots,q\}\\
C_{2}:&=\{1,2,\ldots,2q\}\setminus\{q+1\}\\
C_{3}:&=\{1,2,\ldots,3q\}\setminus\{q+1,2q+1\}
\end{align*}
For every $1\leq j\leq 3$ and $i\in C_{j}$, define $\beta_{i,j}=\sum_{k=i}^{jq}\alpha_{k}$. From \cite[Lemma 2.4]{sskannan}, we have \begin{align*}
	R^{+}(w^{-1})=\{\beta_{i,j}:1\leq j\leq 3,i\in C_{j}\}.
\end{align*}
Note that the map $\psi_{1}:C(w)\longrightarrow U_{w}$ defined by \begin{align}\label{section 3:psi1}
	\psi_{1}(A)=\displaystyle\prod_{\substack{1\leq j\leq 3\\i\in C_{j}}}u_{\beta_{i,j}}(a_{i,j}),
\end{align}for all $A=[a_{i,j}]_{\substack{1\leq i\leq n\\ 1\leq j\leq 3}}\in C(w)$ is an isomorphism of varieties.
Define \begin{align}
	J_{1}:&=\{1,2,\ldots,q\}\label{definition of J1}\\
	 J_{2}:&=\{q+2,q+3,\ldots,2q\}\label{definition of J2}\\ J_{3}:&=\{2q+2,2q+3,\ldots,3q\}\label{definition of J3}
\end{align}
\begin{remark}\label{section 3:remark 1}
	Note that $C_{1}=J_{1}$, $C_{2}=J_{1}\sqcup J_{2}$ and $C_{3}=J_{1}\sqcup J_{2}\sqcup J_{3}$. 
\end{remark}
\begin{lemma}\label{section 3:computation 2}
	\begin{enumerate}
		\item For $1\leq i\leq q$, we have $-\langle w(n\omega_{3}),\lambda_{i}\rangle=3i$.
		\item For $q+1\leq i\leq2q$, we have $-\langle w(n\omega_{3}),\lambda_{i}\rangle=3(i-q)-1$.
		\item  For $2q+1\leq i\leq 3q$, we have $-\langle w(n\omega_{3}),\lambda_{i}\rangle=3(i-2q)-2$.
	\end{enumerate}	
\end{lemma}
\begin{proof}
	Let $w(\omega_{3})=\omega_{3}-\sum_{k=1}^{n-1}a_{i}\alpha_{i}$. In view of \cite[Corollary 1.4]{sskannan} $a_{i}$ is the number of times the simple reflection $s_{i}$ appears in a reduced expression of $w$. From \cref{section 2: eq 1.1}, we have
		\begin{align}\label{section 3:special eq 1.1}
		a_{i}&=\begin{dcases}
			1&\text{$i=1$}\\
			2&\text{$i=2$}\\
			3&\text{$3\leq i\leq q$}\\
			2&\text{$q+1\leq i\leq 2q$}\\
			1&\text{$2q+1\leq i\leq 3q$}
		\end{dcases}
	\end{align}	
From \cite[p.69]{Hum1}, we have 
\begin{align}\label{section 3:special eq 1.2}
	\langle n\omega_{3},\lambda_{i}\rangle&=\begin{dcases}
		i(n-3)&\text{$1\leq i\leq 2$}\\
		3(n-i)&\text{$3\leq i\leq n-1$}
	\end{dcases}
\end{align}
{\it Proof of (1)}: From \cref{section 3:special eq 1.1} and \cref{section 3:special eq 1.2}, we have \begin{align*}
	-\langle w(n\omega_{3}),\lambda_{1}\rangle&=-[(n-3)-n]=3\\
		-\langle w(n\omega_{3}),\lambda_{2}\rangle&=-[2(n-3)-2n]=6\\
	\text{for $3\leq i\leq q$, } -\langle w(n\omega_{3}),\lambda_{i}\rangle&=-[3(n-i)-3n]=3i
\end{align*}
{\it Proof of (2)}: From  \cref{section 3:special eq 1.1} and \cref{section 3:special eq 1.2}, for every $q+1\leq i\leq 2q$, we have
\begin{align*}
	-\langle w(n\omega_{3}),\lambda_{i}\rangle=-[3(n-i)-2n]=3i-n=3i-3q-1
\end{align*}
{\it Proof of (3)}: From  \cref{section 3:special eq 1.1} and \cref{section 3:special eq 1.2}, for every $2q+1\leq i\leq 3q$, we have
\begin{align*}
		-\langle w(n\omega_{3}),\lambda_{i}\rangle=-[3(n-i)-n]=3i-2n=3i-6q-2=3(i-2q)-2
\end{align*}
\end{proof}
\begin{lemma} \label{section 3:computation 1}Fix $(i,j)\in C_{j}\times \{j\}$. Then we have the following:
	\begin{enumerate}
		\item Let $s\in\{1,2,\ldots,q\}$. Then, we have 
		\begin{align*}
			 \langle\beta_{i,j},\lambda_{s}\rangle&=\begin{dcases}
			1 &\text{if $1\leq i\leq s$ and $1\leq j\leq 3$}\\
			0& \text{otherwise}
		\end{dcases}
		\end{align*}
	\item Let $s=q+1$. Then, we have \begin{align*}
		\langle\beta_{i,j},\lambda_{q+1}\rangle=\begin{dcases}
			1 &\text{if $1\leq i\leq q$ and $2\leq j\leq 3$}\\
			0& \text{otherwise}
		\end{dcases}
	\end{align*}
\item Let $s\in\{q+2,q+3,\ldots,2q\}$. Then, we have
\begin{align*}
	\langle\beta_{i,j},\lambda_{s}\rangle&=\begin{dcases}
		1 &\text{if $i\in\{1,2,\ldots,s\}\setminus\{q+1\}$ and $2\leq j\leq 3$}\\
		0& \text{otherwise}
	\end{dcases}
\end{align*}
\item Let $s=2q+1$. Then, we have
\begin{align*}
	\langle\beta_{i,j},\lambda_{s}\rangle=\begin{dcases}
		1 &\text{if $i\in\{1,2,\ldots,2q\}\setminus\{q+1\}$ and $j=3$}\\
		0& \text{otherwise}
	\end{dcases}
\end{align*}
\item Let $s\in\{2q+2,2q+3,\ldots,3q\}$. Then, we have
\begin{align*}
	\langle\beta_{i,j},\lambda_{s}\rangle=\begin{dcases}
		1 &\text{if $i\in\{1,2,\ldots,s\}\setminus\{q+1,2q+1\}$ and $j=3$}\\
		0& \text{otherwise}
	\end{dcases}
\end{align*}
	\end{enumerate}
\end{lemma}
\begin{proof}
	Recall that for every $1\leq j\leq 3$ and $i\in C_{j}$, 
	\begin{align*}
		\beta_{i,j}=\alpha_{i}+\alpha_{i+1}+\cdots+\alpha_{jq}
	\end{align*} 
Thus $\langle \beta_{i,j},\lambda_{s}\rangle\in\{0,1\}$ and  $\langle \beta_{i,j},\lambda_{s}\rangle=1$ if and only if $\alpha_{s}\leq \beta_{i,j}$. Further, $\alpha_{s}\leq \beta_{i,j}$ if and only if $i\leq s\leq jq$.

{\it Proof of (1)}: 
 Since $s\leq q$, we have $s\leq jq $ for all $1\leq j\leq 3$. Thus $i\leq s\leq jq$ if and only if $1\leq j\leq 3$ and $1\leq i\leq s$.

{\it Proof of (2)}: 
 We have $q+1\leq jq$ if and only if $j\in\{2,3\}$. Since $i\in C_{j}$, $i\neq q+1$. Thus $i\leq q+1\leq jq$ if and only if $1\leq i\leq q$ and $j\in\{2,3\}$.

{\it Proof of (3)}: Since $s\geq q+2$, we have $s\leq jq$ if and only if $j\in\{2,3\}$. Further, since $i\neq q+1$, we have $i\leq s$ if and only if $i\in\{1,2,\ldots,s\}\setminus\{q+1\}$.

{\it Proof of (4)}: For $s=2q+1$, we have $s\leq jq $ if and only if $j=3$. Since $i\neq q+1,2q+1$, then $i\leq s$ if and only if $i\in\{1,2,\ldots,2q\}\setminus\{q+1\}$.

{\it Proof of (5)}: Since $2q+2\leq s$, we have $s\leq jq$ if and only if $j=3$. Further, since $i\neq q+1,2q+1$, we have $i\leq s$ if and only if $i\in\{1,2,\ldots,s\}\setminus\{q+1,2q+1\}$.
\end{proof}
%
Let $M_{n\times3}(\mathbb{Z}_{\ge 0})$ denote the set of $n\times 3$ matrices with nonnegative integers entries. Then $M_{n\times3}(\mathbb{Z}_{\ge 0})$ is a monoid with respect to the usual matrix addition.
Consider the sub monoid $M(w)$ of $M_{n\times3}(\mathbb{Z}_{\ge 0})$ defined by 
\begin{align*}
	M(w):=\{A=[a_{i,j}]_{\substack{1\leq j\leq 3\\
			1\leq i\leq n}}\in M_{n\times3}(\mathbb{Z}_{\ge 0}): a_{i,j}=0 \text{ for every $1\leq j\leq 3$ and $i\notin C_{j}$}\}.
\end{align*}
For every $d\in \mathbb{Z}_{\geq 0}$, define
\begin{equation}\label{monoid def 1}
	\mathcal{N}_{d} := \left\{ [m_{i,j}]_{\substack{1\leq j\leq 3\\ 	1\leq i\leq n}} \in M(w) \;\middle|\;
	\begin{aligned}
		& m_{i,1} + m_{i,2} + m_{i,3} = 3d, && 1 \leq i \leq q \\
		& \sum_{i=1}^{q} (m_{i,2} + m_{i,3}) = 2d \\
		& m_{i,2} + m_{i,3} = 3d, && q+2 \leq i \leq 2q \\
		& \sum_{i=1, i \neq q+1}^{2q} m_{i,3} = d \\
		& m_{i,3} = 3d, && 2q+2 \leq i \leq 3q
	\end{aligned} \right\}
\end{equation}
Define the submonoid $\mathcal{N}$ of $M(w)$ by  $\mathcal{N}:=\oplus_{d=0}^{\infty}\mathcal{N}_{d}$.

For every $A=[m_{i,j}]_{\substack{1\leq j\leq 3\\ 	1\leq i\leq n}} \in M(w)$, define \begin{align}\label{section 3:def XA}
	X_{A}:=\prod_{\substack{1\leq j\leq 3\\ 	1\leq i\leq n}} X_{\beta_{i,j}}^{m_{i,j}}.
\end{align}
\begin{proposition}\label{R1 generation of monoid N}
	The monoid $\mathcal{N}$ is generated by $\mathcal{N}_{1}$.
\end{proposition}
\begin{proof}
	Let $d\in\mathbb{N}$ be such that $d\geq 2$. Let $[m_{i,j}]_{\substack{1\leq j\leq 3\\ 1\leq i\leq n}}\in \mathcal{N}_{d}$. Then, we have
		\begin{align}
		\text{ for $1\leq i\leq q$, }&  m_{i,1}+m_{i,2}+m_{i,3}=3d\label{section 2:eq 1.2}\\
		&\sum_{i=1}^{q}(m_{i,2}+m_{i,3})=2d\label{section 2:eq 1.3}\\
		\text{for $q+2\leq i\leq 2q$, }&  m_{i,2}+m_{i,3}=3d\label{section 2:eq 1.4}\\
		&\sum_{\substack{i=1\\i\neq q+1}}^{2q}m_{i,3}=d\label{section 2:eq 1.5}\\
		\text{for $2q+2\leq i\leq 3q$, }& m_{i,3}=3d\label{section 2:eq 1.6}
	\end{align}
We prove that for every $1\leq j\leq 3$ and $1\leq i\leq n$, there exist integers $n_{i,j}$ such that $0\leq n_{i,j}\leq m_{i,j}$ and $[n_{i,j}]_{\substack{1\leq j\leq 3\\ 1\leq i\leq n}}\in\mathcal{N}_{1}$.

 For every $1\leq j\leq 3$ and $i\notin C_{j}$, we take $n_{i,j}=0$. In view of \cref{section 2:eq 1.6}, we take
 \begin{align}
   n_{i,3}=3 \text{ for every $2q+2\leq i\leq 3q$.}
 \end{align}
From \cref{section 2:eq 1.3}, we have $m_{i,2}+m_{i,3}\leq 2d$ for all $1\leq i\leq q$. Therefore, from \cref{section 2:eq 1.2}, we have
\begin{align}\label{section 2:special eq 1.1}
\text{for $1\leq i\leq q$, }	m_{i,1}&=3d-(m_{i,2}+m_{i,3})
	\geq 3d-2d=d\geq 2
\end{align}
From \cref{section 2:eq 1.5}, we have $\sum_{i=1}^{q}m_{i,3}\leq d$. Therefore, from \cref{section 2:eq 1.3}, we have \begin{align}\label{section 2:special eq 1.13}
	\sum_{i=1}^{q}m_{i,2}&=2d-\sum_{i=1}^{q}m_{i,3}
	\geq2d-d=d\geq 2
\end{align}
From \cref{section 2:eq 1.5}, we have $\sum_{i=q+2}^{2q}m_{i,3}\leq d$. Therefore, $m_{i,3}\leq d$ for all $q+2\leq i\leq 2q$. Thus using \cref{section 2:eq 1.4}, we have
\begin{align}\label{section 2:special eq 1.8}
\text{for all $q+2\leq i\leq 2q$, }	m_{i,2}&=3d-m_{i,3}
	\geq 3d-d=2d\geq 4
\end{align}
Since $d\geq 1$, using \cref{section 2:eq 1.5}, there exists $i_{0}\in\{1,2,\ldots,2q\}\setminus\{q+1\}$ such that $m_{i_{0},3}\geq 1$.
We take
\begin{align}\label{section 2:special eq 1.4}
	n_{i_{0},3}=1 \text{ and }n_{i,3}=0 \text{ for all $i\in \{1,2,\ldots,2q\}\setminus\{i_{0},q+1\}$}
\end{align}
 Then we have 
\begin{align}
	\sum_{\substack{i=1\\i\neq q+1}}^{2q}n_{i,3}=1
\end{align}
Since $i_0$ is chosen from $\{1,2,\ldots,2q\}\setminus\{q+1\}=\{1,2,\ldots,q\}\sqcup\{q+2,\ldots,2q\}$, exactly one of the following two cases holds.

\textbf{Case 1:} Assume that $i_{0}\in\{1,2,\ldots,q\}$.

In view of \cref{section 2:special eq 1.8}, we take
 \begin{align}\label{section 2:special eq 1.9}
 	n_{i,2}=3, \text{ for all $q+2\leq i\leq 2q$}
 \end{align} Then, from \cref{section 2:special eq 1.4} and \cref{section 2:special eq 1.9}, for all $q+2\leq i\leq 2q$, we have \begin{align}\label{section 2:special eq 1.10}
 \text{for all $q+2\leq i\leq 2q$, }n_{i,2}+n_{i,3}=3
\end{align}

In view of \cref{section 2:special eq 1.13}, there exists $i_{1}\in\{1,2,\ldots,q\}$ such that $m_{i_{1},2}\geq 1$. We take 
\begin{align}\label{section 2:special eq 1.3}
	n_{i_{1},2}=1 \text{ and } n_{i,2}=0 \text{ for all $i\in\{1,2,\ldots,q\}\setminus\{i_{1}\}$}
\end{align}
Thus, from \cref{section 2:special eq 1.4} and \cref{section 2:special eq 1.3}, we have \begin{align}\label{section 2:special eq 1.14}
	\sum_{i=1}^{q}(n_{i,2}+n_{i,3})=2
\end{align}
Since $m_{i_{0},3}+m_{i_{0},2}\geq 1$, from \cref{section 2:eq 1.3}, we have $m_{i,2}+m_{i,3}\leq 2d-1$ for all $i\in\{1,2,\ldots,q\}\setminus\{i_{0}\}$. Therefore, using \cref{section 2:eq 1.2}, for all $i\in\{1,2,\ldots,q\}\setminus\{i_{0}\}$, we have 
\begin{align*}
	m_{i,1}&=3d-(m_{i,2}+m_{i,3})\\
	&\geq 3d-2d+1=d+1
\end{align*}
Since $d\geq 2$, we have \begin{align}\label{section 3:special eq 1.1.1}
\text{for every $i\in\{1,2,\ldots,q\}\setminus\{i_{0}\}$, }	m_{i,1}\geq 3
\end{align}
\textbf{Subcase 1.1}: Let $i_{0}=i_{1}$. From \cref{section 2:special eq 1.1}, we have $m_{i_{0},1}\geq 2$. Thus, we take $n_{i_{0},1}=1$. Further, in view of \cref{section 3:special eq 1.1.1}, we take
  $n_{i,1}=3$ for all $i\in\{1,2,\ldots,q\}\setminus\{i_{0}\}$. Now using \cref{section 2:special eq 1.4} and \cref{section 2:special eq 1.3}, we have
  \begin{align}\label{section 2:special eq 1.2}
  	\text{for all $1\leq i\leq q$, }n_{i,1}+n_{i,2}+n_{i,3}=3 
  \end{align}
\textbf{Subcase 1.2}: Let $i_{0}\neq i_{1}$. From \cref{section 2:special eq 1.1}, we have $m_{i_{0},1}\geq 2$ and $m_{i_{1},1}\geq 2$. Thus, we take $n_{i_{0},1}=2=n_{i_{1},1}$. Further, in view of \cref{section 3:special eq 1.1.1} we take $n_{i,1}=3$ for all $i\in\{1,2,\ldots,q\}\setminus\{i_{0},i_{1}\}$.
 Now from \cref{section 2:special eq 1.4} and \cref{section 2:special eq 1.3}, we have 
 \begin{align}\label{section 2:special eq 1.6}
 	\text{for all $1\leq i\leq q$, }n_{i,1}+n_{i,2}+n_{i,3}=3
 \end{align}
Thus, from \cref{section 2:special eq 1.2} and \cref{section 2:special eq 1.6}, we have 
\begin{align}\label{section 2:special eq 1.7}
	\text{for all $1\leq i\leq q$, }n_{i,1}+n_{i,2}+n_{i,3}=3.
\end{align}
\textbf{Case 2}: Assume that $i_{0}\in \{q+2,q+3,\ldots,2q\}$.\\
In view of \cref{section 2:special eq 1.8}, we take 
\begin{align}\label{section 2:special eq 1.11}
	n_{i_{0},2}=2\text{ and, } n_{i,2}=3 \text{ for all $i\in\{q+2,\ldots,2q\}\setminus\{i_{0}\}$}
\end{align}
Thus, from \cref{section 2:special eq 1.4} and \cref{section 2:special eq 1.11}, we have \begin{align}\label{section 2:special eq 1.12}
\text{for all $q+2\leq i\leq 2q$, }n_{i,2}+n_{i,3}=3
\end{align}
From \cref{section 2:special eq 1.13}, we have $\sum_{i=1}^{q}m_{i,2}\geq 2$.

\textbf{Subcase 2.1}: Let $m_{i_{2},2}\neq 0$ and $m_{i_{3},2}\neq 0$ for two distinct $i_{2},i_{3}\in\{1,2,\ldots,q\}$. In this case, we take
\begin{align}\label{secion 2:special eq 1.15}
	n_{i_{2},2}=1, n_{i_{3},2}=1 \text{ and  $n_{i,2}=0$ for all $i\in\{1,2,\ldots,q\}\setminus\{i_{2},i_{3}\}$}
\end{align}
Then, from \cref{section 2:special eq 1.4} and \cref{secion 2:special eq 1.15}, we have 
\begin{align}
	\sum_{i=1}^{q}(n_{i,2}+n_{i,3})=2
\end{align}
From \cref{section 2:eq 1.3}, for all $i\in\{1,2,\ldots,q\}\setminus\{i_{2},i_{3}\}$, we have $m_{i,2}+m_{i,3}\leq 2d-2$.  Thus from \cref{section 2:eq 1.2}, 
\begin{align}\label{section 2:special eq 1.16}
	\text{for all $i\in \{1,2,\ldots,q\}\setminus\{i_{2},i_{3}\}$, } m_{i,1}\geq 3d-(m_{i,2}+m_{i,3})\geq d+2\geq 4
\end{align}
In view of \cref{section 2:special eq 1.16} and \cref{section 2:special eq 1.1}, we take 
\begin{align}\label{section 2:special eq 1.17}
	n_{i_{2},1}=2, n_{i_{3},1}=2, \text{ and   for all $i\in\{1,2,\ldots,q\}\setminus\{i_{2},i_{3}\}$, } n_{i,1}=3
\end{align}
Thus, from \cref{section 2:special eq 1.4}, \cref{secion 2:special eq 1.15} and \cref{section 2:special eq 1.17}, we have
\begin{align}\label{section 2:special eq 1.18}
	\text{for all $1\leq i\leq q$, }n_{i,1}+n_{i,2}+n_{i,3}=3
\end{align}
\textbf{Subcase 2.2}: Let $i_{4}\in\{1,2,\ldots,q\}$ be the unique integer such that $m_{i_{4},2}\neq 0$. Then $m_{i_{4},2}\geq 2$. In this case, we take \begin{align}\label{section 2:special eq 1.19}
	n_{i_{4},2}=2, \text{ and  for all $i\in\{1,2,\ldots,q\}\setminus\{i_{4}\}$, }n_{i,2}=0
\end{align}
Then from \cref{section 2:special eq 1.4} and \cref{section 2:special eq 1.19}, we have
\begin{align}
	\sum_{i=1}^{q}(n_{i,2}+n_{i,3})=2
\end{align}
From \cref{section 2:eq 1.3}, for all $i\in\{1,2,\ldots,q\}\setminus\{i_{4}\}$, we have $m_{i,2}+m_{i,3}\leq 2d-2$. Thus from \cref{section 2:eq 1.2},
\begin{align}\label{section 2:special eq 1.20}
	\text{for all $i\in\{1,2,\ldots,q\}\setminus\{i_{4}\}$, } m_{i,1}\geq 3d-(m_{i,2}+m_{i,3})\geq d+2\geq 4
\end{align}
In view of \cref{section 2:special eq 1.20} and \cref{section 2:special eq 1.1}, we take
\begin{align}\label{section 2:special eq 1.21}
	n_{i_{4},1}=1 \text{, and  for all $i\in\{1,2,\ldots,q\}\setminus\{i_{4}\}$, }n_{i,1}=3
\end{align}
Thus, from \cref{section 2:special eq 1.4}, \cref{section 2:special eq 1.19} and \cref{section 2:special eq 1.21}, we have 
\begin{align}
	\text{for all $1\leq i\leq q$, we have } n_{i,1}+n_{i,2}+n_{i,3}=3
\end{align}
\end{proof}
\begin{lemma}\label{existence of section} For every $A\in\mathcal{N}_{1}$, there exists  $s_{A}\in H^{0}(X(w),\mathcal{L}(n\omega_{3}))^{T}$ such that $\psi^{*}(s_{A})=\pm X_{A}$.
\end{lemma}
\begin{proof}  Let $A=[n_{i,j}]\in\mathcal{N}_{1}$. Then  $X_{A}=\prod_{j=1}^{3}\prod_{i\in C_{j}}X_{\beta_{i,j}}^{n_{i,j}}$. Further, in view of \cref{section 3:remark 1}, we have
		\begin{align}
				\text{ for $i\in J_{1}$, } &  n_{i,1}+n_{i,2}+n_{i,3}=3\label{R1 factor:eq 1.1}\\
				&\sum_{i\in J_{1}}(n_{i,2}+n_{i,3})=2\label{R1 factor:eq 1.2}\\
				\text{for $i\in J_{2}$, }&  n_{i,2}+n_{i,3}=3\label{R1 factor:eq 1.3}\\
				&\sum_{i\in J_{1}\sqcup J_{2}}n_{i,3}=1\label{R1 factor:eq 1.4}\\
				\text{for $i\in J_{3}$, }& n_{i,3}=3\label{R1 factor:eq 1.5}
		\end{align}
		
		In view of \cref{R1 factor:eq 1.4}, exactly one of the following two cases hold.  
		
\textbf{Case 1}: Assume there exists $i_{3}\in J_{2}$ such that $n_{i_{3},3}=1$.
	
	Then from \cref{R1 factor:eq 1.4}, for all $i\in J_{1}\sqcup J_{2}\setminus\{i_{3}\}$, we have $n_{i,3}=0$.
	Now, from \cref{R1 factor:eq 1.3}, we have  $n_{i_{3},2}=2$ and $n_{i,2}=3$ for every $i\in J_{2}\setminus\{i_{3}\}$. From \cref{R1 factor:eq 1.4}, $\sum_{i\in J_{1}}n_{i,3}=0$. 
	Let
	$$\{b_{1},b_{2},\ldots,b_{q-2}\}:=\{i\in J_{2}:i\neq i_{3}\}\uparrow$$
	$$\{c_{1},\ldots,c_{q-2}\}:=\{2q+2,\ldots,3q-1\}\uparrow$$
	From \cref{R1 factor:eq 1.2}, we have $\sum_{i\in J_{1}}n_{i,2}=2$.
	
	\textbf{Subcase 1.1}: Let $n_{i_{2},2}=2$ for some $i_{2}\in J_{1}$. Then $n_{i,2}=0$ for all $i\in J_{1}\setminus\{i_{2}\}$.\\
	Since for all $i\in J_{1}$, $n_{i,3}=0$, using \cref{R1 factor:eq 1.1}, we have $n_{i_{2},1}=1$ and $n_{i,1}=3$ for every $i\in J_{1}\setminus\{i_{2}\}$.\\
	Fix $i_{1}\in J_{1}\setminus\{i_{2}\}$. Let
	$$\{a_{1},\ldots,a_{q-2}\}:=\{i\in J_{1}:i\neq i_{1},i_{2}\}\uparrow$$
	
	Then using the identification in \cref{section 3:psi1} and evaluating the $3\times 3$ minors, we can see the following:
	\begin{enumerate}
		\item for $1\leq i\leq q-2$, we have $\psi^{*}(p_{a_{i},b_{i},c_{i}})=\pm X_{\beta_{a_{i},1}}X_{\beta_{b_{i},2}}X_{\beta_{c_{i},3}}$
		\item  $\psi^{*}(p_{i_{2},2q+1,i_{3}})=\pm X_{\beta_{i_{2},1}}X_{\beta_{i_{3},3}}$
		\item $\psi^{*}(p_{i_{2},q+1,3q})=\pm X_{\beta_{i_{2},2}}X_{\beta_{3q,3}}$
		\item $\psi^{*}(p_{i_{1},2q+1,3q})=\pm X_{\beta_{i_{1},1}}X_{\beta_{3q,3}}$
		\item $\psi^{*}(p_{i_{1},i_{3},3q+1})=\pm X_{\beta_{i_{1},1}}X_{\beta_{i_{3},2}}$
	\end{enumerate}
Define 
\begin{align*}
	s_{A}:=(\prod_{j=1}^{q-2}p_{a_{j},b_{j},c_{j}}^{3})(p_{i_{2},2q+1,i_{3}})(p_{i_{2},q+1,3q}^{2})(p_{i_{1},2q+1,3q})(p_{i_{1},i_{3},3q+1}^{2})p_{w}.
\end{align*}
Then we have $\psi^{*}(s_{A})=\pm X_{A}$.

\textbf{Subcase 1.2}: Assume that there exists $j_{2}\neq k_{2}\in J_{1}$ such that $n_{j_{2},2}=n_{k_{2},2}=1$. Then $n_{i,2}=0$ for all $i\in J_{1}\setminus\{j_{2},k_{2}\}$.\\
Since for all $i\in J_{1}$, $n_{i,3}=0$, using \cref{R1 factor:eq 1.1}, we have $n_{j_{2},1}=n_{k_{2},1}=2$ and $n_{i,1}=3$ for all $i\in J_{1}\setminus\{j_{2},k_{2}\}$. Let 
$$ \{d_{1},\ldots,d_{q-2}\}:=\{i\in J_{1}:i\neq j_{2},k_{2}\}\uparrow$$
It is easy to see the following:
\begin{enumerate}
	\item for every $1\leq i\leq q-2$, we have $\psi^{*}(p_{d_{i},b_{i},c_{i}})=\pm X_{\beta_{d_{i},1}}X_{\beta_{b_{i},2}}X_{\beta_{c_{i},3}}$
	\item $\psi^{*}(p_{j_{2},q+1,3q})=\pm X_{\beta_{j_{2},2}}X_{\beta_{3q,3}}$
	\item $\psi^{*}(p_{k_{2},q+1,3q})=\pm X_{\beta_{k_{2},2}}X_{\beta_{3q,3}}$
	\item $\psi^{*}(p_{j_{2},2q+1,3q})=\pm X_{\beta_{j_{2},1}}X_{\beta_{3q,3}}$
	\item $\psi^{*}(p_{j_{2},2q+1,i_{3}})=\pm X_{\beta_{j_{2},1}}X_{\beta_{i_{3},3}}$
	\item $\psi^{*}(p_{k_{2},i_{3},3q+1})=\pm X_{\beta_{k_{2},1}}X_{\beta_{i_{3},2}}$
\end{enumerate}
Define
\begin{align*}
	s_{A}:=(\prod_{j=1}^{q-2}p_{d_{j},b_{j},c_{j}}^{3})(p_{j_{2},q+1,3q})p_{k_{2},q+1,3q}p_{j_{2},2q+1,3q}p_{j_{2},2q+1,i_{3}}p_{k_{2},i_{3},3q+1}^{2}p_{w}.
\end{align*}
Then we can see
$\psi^{*}(s_{A})=\pm X_{A}$.

\textbf{Case 2}: Assume that there exists $l_{3}\in J_{1}$ such that $n_{l_{3},3}=1$.\\
From \cref{R1 factor:eq 1.4}, we have $n_{i,3}=0$ for all $i\in J_{1}\setminus\{l_{3}\}\sqcup J_{2}$.
 Let 
$$\{e_{1},e_{2},\ldots,e_{q-1}\}:=\{i\in J_{1}:i\neq l_{3}\}\uparrow$$
 From \cref{R1 factor:eq 1.2}  we have $\sum_{i\in J_{1}}n_{i,2}=1$.
 
\textbf{Subcase 2.1}: Assume that $n_{l_{3},2}=1$. Then $n_{i,2}=0$ for all $i\in J_{1}\setminus\{l_{3}\}$.
From \cref{R1 factor:eq 1.1}, we have $n_{l_{3},1}=1$ and $n_{i,1}=3$ for all $i\in J_{1}\setminus\{l_{3}\}$. 

Define
\begin{align}
	s_{A}=(\prod_{j=1}^{q-1}p_{e_{j},q+1+j,2q+1+j}^{3})p_{l_{3},2q+1,3q+1}p_{l_{3},q+1,3q+1}p_{l_{3},q+1,2q+1}p_{w}.
\end{align}
Then, we can see that 
$\psi^{*}(s_{A})=\pm X_{A}$.

\textbf{Subcase 2.2}: Let $r_{3}\in J_{1}\setminus\{l_{3}\}$ be such that $n_{r_{3},2}=1$. Then $n_{i,2}=0$ for all $i\in J_{1}\setminus\{r_{3}\}$.\\
From \cref{R1 factor:eq 1.1}, we have $n_{r_{3},1}=2$ and $n_{l_{3},1}=2$ and for all $i\in J_{1}\setminus\{r_{3},l_{3}\}$, $n_{i,1}=3 $. Let 
$$\{f_{1},\ldots,f_{q-2}\}=\{i\in J_{1}: i\neq l_{3},r_{3}\}\uparrow$$
It is easy to see the following:
\begin{enumerate}
	\item $\psi^{*}(p_{r_{3},q+1,3q})=\pm X_{\beta_{r_{3},2}}X_{\beta_{3q,3}}$
	\item $\psi^{*}(p_{l_{3},2q,3q})=\pm X_{\beta_{l_{3},1}}X_{\beta_{2q,2}}X_{\beta_{3q,3}}$
	\item $\psi^{*}(p_{r_{3},2q,3q+1})=\pm X_{\beta_{r_{3},1}}X_{\beta_{2q,2}}$
	\item $\psi^{*}(p_{r_{3},2q+1,3q+1})=\pm X_{\beta_{r_{3},1}}$
	\item $\psi^{*}(p_{l_{3},q+1,2q+1})=\pm X_{\beta_{l_{3},3}}$
\end{enumerate}
Define
\begin{align*}
	s_{A}=(\prod_{j=1}^{q-2}p_{f_{j},q+1+j,2q+1+j}^{3})(p_{r_{3},q+1,3q})(p_{l_{3},2q,3q}^{2})(p_{r_{3},2q,3q+1})(p_{r_{3},2q+1,3q+1})(p_{l_{3},q+1,2q+1})p_{w}.
\end{align*}
Then we have 
$\psi^{*}(s_{A})=\pm X_{A}$.

{\it $T$-invariance of $s_{A}$}: Since $T$-weight of $\psi^{*}(s_{A})$ is $-\sum_{j=1}^{3}\sum_{i\in C_{j}}n_{i,j}\beta_{i,j}$. From \cref{remark 1.2}, $T$-weight $\gamma_{A}$ of $s_{A}$ is 
\begin{align*}
	\gamma_{A}=-\sum_{j=1}^{3}\sum_{i\in C_{j}}n_{i,j}\beta_{i,j}-w(n\omega_{3}).
\end{align*}
Now using \cref{section 3:computation 1}, \cref{section 3:computation 2}, and \cref{R1 factor:eq 1.1} to \cref{R1 factor:eq 1.5}, we have $\langle \gamma_{A},\lambda_{s}\rangle=0$ for all $1\leq s\leq n-1$. Thus $s_{A}$ is $T$-invariant.
\end{proof}
For every $d\in \mathbb{Z}_{\geq 0}$, let $R_{1}^{(d)}:=H^{0}(X(w),\mathcal{L}(dn\omega_{3}))^{T}$. Define $R_{1}:=\oplus_{d=0}^{\infty}R_{1}^{(d)}$.

For a monomial $F=\prod_{j=1}^{3}\prod_{i\in C_{j}}X_{\beta_{i,j}}^{m_{i,j}}$, we define a matrix $A_{F}=[a_{i,j}]\in M(w)$ such that 
\begin{align*}
	a_{i,j}&=\begin{dcases}
		m_{i,j}&\text{ for $1\leq j\leq 3$, and $i\in C_{j}$}\\
		0&\text{otherwise}
	\end{dcases}
\end{align*}	
Then note that $X_{A_{F}}=F$ (see \cref{section 3:def XA}).
\begin{lemma}\label{R is R1 generated}
$R_{1}$ is generated by $R_{1}^{(1)}$ as $\mathbb{C}$-algebra.
\end{lemma}
\begin{proof}
	Fix $d\geq 2$. Let $s\in R_{1}^{(d)}$.\\ Let $\psi^{*}(s)=\sum_{l=1}^{m}c_{l}F_{l}$, where $c_{l}\in \mathbb{C}$ and $F_{l}$ is a monomial in $X_{\beta_{i,j}}$'s $(1\leq j\leq 3, i\in C_{j})$. \\
	For every $1\leq l\leq m$, let $F_{l}=\prod_{j=1}^{3}\prod_{i\in C_{j}}X_{\beta_{i,j}}^{m_{i,j}(l)}$. Since $s$ is $T$-invariant, from \cref{weight of res of invariant section}, $T$ weight of $\psi^{*}(s)$ is $w(dn\omega_{3})$. Thus, we have
	\begin{align*}
		-\sum_{j=1}^{3}\sum_{i\in C_{j}}m_{i,j}(l)\beta_{i,j}=w(dn\omega_{3})
	\end{align*}
Taking the pairing with $\lambda_{s}$ for $1\leq s\leq n-1$ and using \cref{section 3:computation 1} and \cref{section 3:computation 2}, we get
\begin{align}
	\text{for $1\leq s\leq q$, }&\sum_{i=1}^{s}(m_{i,1}(l)+m_{i,2}(l)+m_{i,3}(l))=3sd\label{section 3:special eq 1.3}\\
	\text{for $s=q+1$, }&\sum_{i=1}^{q}(m_{i,2}(l)+m_{i,3}(l))=2d\label{section 3:special eq 1.4}\\
	\text{for $q+2\leq s\leq 2q$, }&\sum_{\substack{i=1\\i\neq q+1}}^{s}(m_{i,2}(l)+m_{i,3}(l))=d(3s-3q-1)\label{section 3:special eq 1.5}\\
	\text{for $s=2q+1$, }&\sum_{\substack{i=1\\i\neq q+1}}^{2q}m_{i,3}(l)=d\label{section 3:special eq 1.6}\\
	\text{for $2q+2\leq s\leq 3q$, }&\sum_{\substack{i=1\\i\neq q+1,2q+1}}^{s}m_{i,3}(l)=d(3s-6q-2)\label{section 3:special eq 1.7}
\end{align}
Then using the system of equations \cref{section 3:special eq 1.3} to \cref{section 3:special eq 1.7} and subtracting the equation for $s$ from that of $s+1$ for all $s\in\{1,2,\ldots,n-1\}\setminus\{q,2q\}$, we get the following system of equations:
\begin{align}
	\text{ for $1\leq i\leq q$},& \  m_{i,1}(l)+m_{i,2}(l)+m_{i,3}(l)=3d\\
	&\sum_{i=1}^{q}(m_{i,2}(l)+m_{i,3}(l))=2d\\
	\text{for $q+2\leq i\leq 2q$},& \  m_{i,2}(l)+m_{i,3}(l)=3d\\
	&\sum_{\substack{i=1\\i\neq q+1}}^{2q}m_{i,3}(l)=d\\
	\text{for $2q+2\leq i\leq 3q$},&\  m_{i,3}(l)=3d
\end{align}
Then for every $1\leq l\leq m$, $A_{F_{l}}\in \mathcal{N}_{d}$. Further, $X_{A_{F_{l}}}=F_{l}$. From \cref{R1 generation of monoid N}, $A_{F_{l}}=\sum_{k=1}^{d}A_{F_{l}}(k)$, where $A_{F_{l}}(k)\in \mathcal{N}_{1}$ for every $1\leq k\leq d$.

Thus, we have $F_{l}=\prod_{k=1}^{d}X_{A_{F_{l}}(k)}$.
From \cref{existence of section}, for every $1\leq k\leq d$, $X_{A_{F_{l}}(k)}\in \psi^{*}(R_{1}^{(1)})$. Therefore, $F_{l}=\psi^{*}(s_{l})$ for some $s_{l}\in Sym^{d}(R_{1}^{(1)})$. Hence, $\psi^{*}(s)=\psi^{*}(\sum_{l=1}^{m}c_{l}s_{l})$. Since $\psi$ is dominant morphism, $\psi^{*}$ is injective. Thus, we have $s=\sum_{l=1}^{m}c_{l}s_{l}$. Hence, $s\in Sym^{d}(R_{1}^{(1)})$.
\end{proof}
\begin{corollary}\label{section 3:cor 1}
	$R_{1}$ is generated by $\{s_{A}:A\in \mathcal{N}_{1}\}$ as $\mathbb{C}$-algebra.
\end{corollary}
\begin{proof}
	The proof follows from the proof of \cref{R is R1 generated}.
\end{proof}
\begin{theorem}\label{main result 1}
	The GIT quotient $\GmodX{T}{(X(w))}{\mathcal{L}(n\omega_{3})}$ is projectively normal with respect to the descent of the very ample line bundle $\mathcal{L}(n\omega_{3})$.
\end{theorem}
\begin{proof}
	We have $\GmodX{T}{(X(w))}{\mathcal{L}(n\omega_{3})}=\mathrm{Proj}(R_{1})$. Since $X(w)$ is normal, the quotient   $\GmodX{T}{(X(w))}{\mathcal{L}(n\omega_{3})}$ is normal. Now the proof follows from  \cref{R is R1 generated} and \cite[Ex. 5.14]{Har}.
\end{proof}
\subsection{Description of semistable locus}  In this section, we find a description of the semistable locus $X(w)^{ss}_{T}(\mathcal{L}(n\omega_3))$ using the set of generators of the ring of $T$-invariants obtained in \cref{section 3:cor 1}.
\begin{theorem}\label{section 3:semistable locus}
	Let $u\in U_{w}$. Then $uwP/P\in X(w)^{ss}_{T}(\mathcal{L}(n\omega_{3}))$ if and only if $u$ satisfies the following conditions:
	\begin{enumerate}[label=(\alph*)]
		\item $X_{\beta_{i,1}}(u)\neq 0$ for all $i\in J_{1}$
		\item $X_{\beta_{i,2}}(u)\neq 0$ for all $i\in J_{2}$
		\item $X_{\beta_{i,3}}(u)\neq 0$ for all $i\in J_{3}$
		\item $X_{\beta_{i,2}}(u)\neq 0$ for some $i\in J_{1}$
		\item  $X_{\beta_{i,3}}(u)\neq 0$ for some $i\in J_{1}\sqcup J_{2}$.
	\end{enumerate}
\end{theorem}
\begin{proof} $(:\Rightarrow)$ Let $x=uwP/P$. Since $x\in X(w)^{ss}_{T}(\mathcal{L}(n\omega_{3}))$, from \cref{section 3:cor 1}, there exists $A=[m_{i,j}]\in\mathcal{N}_{1}$ such that $s_{A}(x)\neq 0$.
	Since $\psi^{*}(s_{A})=\pm X_{A}$, we have 
	\begin{align}\label{section 3: eq 1.1.1}
			s_{A}(x)=\pm X_{A}(u)=\pm\prod_{j=1}^{3}\prod_{i\in C_{j}}(X_{\beta_{i,j}}(u))^{m_{i,j}}\neq 0
	\end{align}
	
	Then from \cref{monoid def 1}, and using the definition of $J_{1}, J_{2}, J_{3}$ (see \cref{definition of J1},\cref{definition of J2},\cref{definition of J3}), we have
	\begin{align}
		\text{ for $i\in J_{1}$, } &  m_{i,1}+m_{i,2}+m_{i,3}=3\label{eq 1.1}\\
		&\sum_{i\in J_{1}}(m_{i,2}+m_{i,3})=2\label{eq 1.2}\\
		\text{for $i\in J_{2}$, }&  m_{i,2}+m_{i,3}=3\label{eq 1.3}\\
		&\sum_{i\in J_{1}\sqcup J_{2}}m_{i,3}=1\label{eq 1.4}\\
		\text{for $i\in J_{3}$, }& m_{i,3}=3\label{eq 1.5}
	\end{align}
	From \cref{eq 1.2}, for all $i\in J_{1}$, we have $m_{i,2}+m_{i,3}\leq 2$. Therefore, from \cref{eq 1.1}, for all $i\in J_{1}$, we have 
	\begin{align}
		m_{i,1}=3-(m_{i,2}+m_{i,3})\geq 3-2=1
	\end{align}
	Thus from \cref{section 3: eq 1.1.1}, $X_{\beta_{i,1}}(u)\neq 0$ for all $i\in J_{1}$. This implies $(a)$.
	
	From \cref{eq 1.3} and \cref{eq 1.4}, for all $i\in J_{2}$, we have
	\begin{align}
		m_{i,2}=3-m_{i,3}\geq 3-1=2
	\end{align}
	Hence from \cref{section 3: eq 1.1.1}, for all $i\in J_{2}$, we have $X_{\beta_{i,2}}(u)\neq 0$. This implies $(b)$.
	
	From \cref{eq 1.5} and \cref{section 3: eq 1.1.1}, for all $i\in J_{3}$, $X_{\beta_{i,3}}(u)\neq 0$. This proves $(c)$.
	
	From \cref{eq 1.4}, we have $\sum_{i\in J_{1}}m_{i,3}\leq 1$. Then from \cref{eq 1.2}, we have
	\begin{align}
		\sum_{i\in J_{1}}m_{i,2}=2-\sum_{i\in J_{1}}m_{i,3}\geq 2-1=1
	\end{align}
	Now from \cref{section 3: eq 1.1.1}, we have $X_{\beta_{i,2}}(u)\neq 0$ for some $i\in J_{1}$. This proves $(d)$.
	
	From \cref{eq 1.4} and \cref{section 3: eq 1.1.1}, we have $X_{\beta_{i,3}}(u)\neq 0$ for some $i\in J_{1}\sqcup J_{2}$. This implies $(e)$.
	
	$(\Leftarrow:)$ Conversely, assume that $u$ satisfies the conditions $(a)-(e)$ of the Theorem. In view of condition $(e)$, there exists $i_{0}\in J_{1}\sqcup J_{2}$ such that $X_{\beta_{i_{0},3}}(u)\neq 0$. From condition $(d)$ there exists $i_{1}\in J_{1}$ such that $X_{\beta_{i_{1},2}}(u)\neq 0$.
	
	\textbf{Case 1}: Assume that $i_{0}\in J_{1}$.\\ If $i_{0}=i_{1}$, then consider the monomial \begin{align}
		F_{1}=(\prod_{i\in J_{1}\setminus\{i_{1}\}}X_{\beta_{i,1}}^{3})X_{\beta_{i_{1},1}}(\prod_{i\in J_{2}}X_{\beta_{i,2}}^{3})X_{\beta_{i_{1},2}}(\prod_{i\in J_{3}}X_{\beta_{i,3}}^{3})X_{\beta_{i_{0},3}}
	\end{align}
If $i_{0}\neq i_{1}$, consider the monomial 
\begin{align}
	F_{2}=(\prod_{i\in J_{1}\setminus\{i_{0},i_{1}\}}X_{\beta_{i,1}}^{3})X_{\beta_{i_{0},1}}^{2}X_{\beta_{i_{1},1}}^{2}(\prod_{i\in J_{2}}X_{\beta_{i,2}}^{3})X_{\beta_{i_{1},2}}(\prod_{i\in J_{3}}X_{\beta_{i,3}}^{3})X_{\beta_{i_{0},3}}
\end{align}
\textbf{Case 2}: Assume that $i_{0}\in J_{2}$.
Then consider the monomial
\begin{align}
	F_{3}=(\prod_{i\in J_{1}\setminus\{i_{1}\}}X_{\beta_{i,1}}^{3})X_{\beta_{i_{1},1}}(\prod_{i\in J_{2}\setminus\{i_{0}\}}X_{\beta_{i,2}}^{3})X_{\beta_{i_{0},2}}^{2}X_{\beta_{i_{1},2}}^{2}(\prod_{i\in J_{3}}X_{\beta_{i,3}}^{3})X_{\beta_{i_{0},3}}
\end{align}
In both cases, we have $A_{F_i}\in\mathcal{N}_1$ for all $i=1,2,3$. From \cref{existence of section}, $\psi^{*}(s_{A_{F_{i}}})=\pm X_{A_{F_i}}=\pm F_{i}$ for $1\leq i\leq 3$. Now, using the given conditions, we have $s_{A_{F_{i}}}(x)=\pm F_{i}(u)\neq 0$. Since $s_{A_{F_{i}}}$ is a $T$-invariant section, $x$ is a semistable point.
\end{proof}
\section{Projective normality  for $n\equiv 2\pmod 3$}\label{Section 4} In this section, we prove the GIT quotient $\GmodX{T}{X(w_{3,n})}{\mathcal{L}(n\omega_{3})}$ is projectively normal with respect to the descent of the line bundle $\mathcal{L}(n\omega_{3})$, when $n\equiv 2\ (mod \ 3)$.

Fix $q\in \mathbb{N}$ such that $q\geq 2$. Let $n=3q+2$. Let $G=PSL(n,\mathbb{C})$. We have 
\begin{align}\label{Section 3: reduced expression}
	w_{3,n}=(s_{q} s_{q-1}\cdots s_{1})(s_{2q+1}s_{2q}\cdots s_{2})(s_{3q+1}s_{3q}\cdots s_{3})
\end{align}
For notational simplicity, we denote $w_{3,n}$ by $v$. Define
\begin{align*}
	D_{1}:&=\{1,2,\ldots,q\}\\
	D_{2}:&=\{1,2,\ldots,2q+1\}\setminus\{q+1\}\\
	D_{3}:&=\{1,2,\ldots,3q+1\}\setminus\{q+1,2q+2\}
\end{align*}
For every $i\in D_{1}$, define $\gamma_{i,1}=\sum_{k=i}^{q}\alpha_{k}$. For $j\in \{2,3\}$ and $i\in D_{j}$, define $\gamma_{i,j}=\sum_{k=i}^{jq+1}\alpha_{k}$. From \cite[Lemma 2.4]{sskannan}, we have $R^{+}(v^{-1})=\{\gamma_{i,j}:1\leq j\leq 3 \text{ and } i\in D_{j}\}$.

Note that the map $\psi_{1}:C(v)\longrightarrow U_{v}$ defined by \begin{align}\label{section 4:psi1}
	\psi_{1}(A)=\displaystyle\prod_{\substack{1\leq j\leq 3\\i\in D_{j}}}u_{\gamma_{i,j}}(a_{i,j}),
\end{align}for all $A=[a_{i,j}]_{\substack{1\leq i\leq n\\ 1\leq j\leq 3}}\in C(v)$, is an isomorphism of varieties. 
Define 
\begin{align*}
	K_{1}:&=\{1,2,\ldots,q\}\\
	K_{2}:&=\{q+2,q+3,\ldots,2q+1\}\\
	K_{3}:&=\{2q+3,2q+4,\ldots,3q+1\}
\end{align*}
\begin{remark}\label{section 4: remark 1}
	We have $D_{1}=K_{1}$, $D_{2}=K_{1}\sqcup K_{2}$ and $D_{3}=K_{1}\sqcup K_{2}\sqcup K_{3}$.
\end{remark}
\begin{lemma}\label{section 4:computation 1}
	\begin{enumerate}
		\item For every $1\leq i\leq q$, we have $-\langle v(n\omega_{3}),\lambda_{i}\rangle=3i$.
		\item For every $q+1\leq i\leq 2q+1$, we have $-\langle v(n\omega_{3}),\lambda_{i}\rangle=3(i-q)-2$.
		\item For every $2q+2\leq i\leq 3q+1$, we have $-\langle v(n\omega_{3}),\lambda_{i}\rangle=3(i-2q-1)-1$.
		\end{enumerate}
\end{lemma}
\begin{proof}
	Let $v(\omega_{3})=\omega_{3}-\sum_{k=1}^{n-1}b_{i}\alpha_{i}$. Note that $b_{i}$ is the number of times the simple reflection $s_{i}$ appears in a reduced expression of $v$. From \cref{Section 3: reduced expression}, we have
\begin{align}\label{section 4:special eq 1.1}
	b_{i}&=\begin{dcases}
		1&\text{$i=1$}\\
		2&\text{$i=2$}\\
		3&\text{$3\leq i\leq q$}\\
		2&\text{$q+1\leq i\leq 2q+1$}\\
		1&\text{$2q+2\leq i\leq 3q+1$}
	\end{dcases}
\end{align}	
From \cite[p.69]{Hum1}, we have 
\begin{align}\label{section 4:special eq 1.2}
	\langle n\omega_{3},\lambda_{i}\rangle&=\begin{dcases}
		i(n-3)&\text{$1\leq i\leq 2$}\\
		3(n-i)&\text{$3\leq i\leq n-1$}
	\end{dcases}
\end{align}
{\it Proof of (1)}: From \cref{section 4:special eq 1.1} and \cref{section 4:special eq 1.2}, we have
\begin{align*}
	-\langle v(n\omega_{3}),\lambda_{1}\rangle&=-[n-3-n]=3\\
	-\langle v(n\omega_{3}),\lambda_{2}\rangle&=-[2(n-3)-2n]=6\\
	\text{for $3\leq i\leq q$, }-\langle v(n\omega_{3}),\lambda_{i}\rangle&=-[3(n-i)-3n]=3i
\end{align*}
{\it Proof of (2)}: From \cref{section 4:special eq 1.1} and \cref{section 4:special eq 1.2}, for $q+1\leq i\leq 2q+1$, we have
\begin{align*}
		-\langle v(n\omega_{3}),\lambda_{i}\rangle&=-[3(n-i)-2n]=3i-n=3i-3q-2
\end{align*}
{\it Proof of (3)}: From \cref{section 4:special eq 1.1} and \cref{section 4:special eq 1.2}, for $2q+2\leq i\leq 3q+1$, we have 
\begin{align*}
	-\langle v(n\omega_{3}),\lambda_{i}\rangle&=-[3(n-i)-n]=3i-2n=3i-6q-4
\end{align*}
\end{proof}
\begin{lemma}\label{section 4:computation 2}
	Fix $(i,j)\in D_{j}\times\{j\}$.  Then we have the following:
	\begin{enumerate}
		\item Let $s\in\{1,2,\ldots,q\}$. Then, we have 
		\begin{align*}
			\langle\gamma_{i,j},\lambda_{s}\rangle=\begin{dcases}
				1 &\text{if $1\leq i\leq s$ and $1\leq j\leq 3$}\\
				0& \text{otherwise}
			\end{dcases}
		\end{align*}
		\item Let $s=q+1$. Then, we have \begin{align*}
			\langle\gamma_{i,j},\lambda_{q+1}\rangle=\begin{dcases}
				1 &\text{if $1\leq i\leq q$ and $2\leq j\leq 3$}\\
				0& \text{otherwise}
			\end{dcases}
		\end{align*}
		\item Let $s\in\{q+2,q+3,\ldots,2q+1\}$. Then, we have
		\begin{align*}
			\langle\gamma_{i,j},\lambda_{s}\rangle=\begin{dcases}
				1 &\text{if $i\in\{1,2,\ldots,s\}\setminus\{q+1\}$ and $2\leq j\leq 3$}\\
				0& \text{otherwise}
			\end{dcases}
		\end{align*}
		\item Let $s=2q+2$. Then, we have
		\begin{align*}
			\langle\gamma_{i,j},\lambda_{s}\rangle=\begin{dcases}
				1 &\text{if $i\in\{1,2,\ldots,2q+1\}\setminus\{q+1\}$ and $j=3$}\\
				0& \text{otherwise}
			\end{dcases}
		\end{align*}
		\item Let $s\in\{2q+3,2q+4,\ldots,3q+1\}$. Then, we have
		\begin{align*}
			\langle\gamma_{i,j},\lambda_{s}\rangle=\begin{dcases}
				1 &\text{if $i\in\{1,2,\ldots,s\}\setminus\{q+1,2q+2\}$ and $j=3$}\\
				0& \text{otherwise}
			\end{dcases}
		\end{align*}
	\end{enumerate}
\end{lemma}
\begin{proof}
	The proof is similar to that of \cref{section 3:computation 1}.
\end{proof}
Consider the submonoid $M(v)$ of $M_{n\times3}(\mathbb{Z}_{\ge 0})$ defined by 
\begin{align}
	M(v):=\{A=[a_{i,j}]_{\substack{1\leq j\leq 3\\
	1\leq i\leq n}}\in M_{n\times3}(\mathbb{Z}_{\ge 0}): a_{i,j}=0 \text{ for every $1\leq j\leq 3$ and $i\notin D_{j}$}\}
\end{align}
For every $d\in \mathbb{Z}_{\geq 0}$, define
\begin{equation}\label{monoid def 2}
\mathcal{M}_{d} := \left\{ [m_{i,j}]_{\substack{1\leq j\leq 3\\ 	1\leq i\leq n}} \in M(v) \;\middle|\;
\begin{aligned}
	& m_{i,1} + m_{i,2} + m_{i,3} = 3d, && 1 \leq i \leq q \\
	& \sum_{i=1}^{q} (m_{i,2} + m_{i,3}) = d \\
	& m_{i,2} + m_{i,3} = 3d, && q+2 \leq i \leq 2q+1 \\
	& \sum_{i=1, i \neq q+1}^{2q+1} m_{i,3} = 2d \\
	& m_{i,3} = 3d, && 2q+3 \leq i \leq 3q+1
\end{aligned} \right\}
\end{equation}
Define the submonoid $\mathcal{M}$ of $M(v)$ by  $\mathcal{M}:=\oplus_{d=0}^{\infty}\mathcal{M}_{d}$.

For every $A=[m_{i,j}]_{\substack{1\leq j\leq 3\\ 	1\leq i\leq n}} \in M(v)$, define \begin{align}\label{section 4:def XA}
	X_{A}:=\prod_{\substack{1\leq j\leq 3\\ 	1\leq i\leq n}} X_{\gamma_{i,j}}^{m_{i,j}}.
\end{align}
\begin{lemma}\label{R1 generation: case 2}
The monoid $\mathcal{M}$ is generated by $\mathcal{M}_{1}$.
\end{lemma}
\begin{proof} Let $d\in\mathbb{N}$ be such that $d\geq 2$.
Let $[m_{i,j}]_{\substack{1\leq j\leq 3\\ 	1\leq i\leq n}}\in \mathcal{M}_{d}$. Then, we have
	\begin{align}
	\text{ for $1\leq i\leq q$, } &  m_{i,1}+m_{i,2}+m_{i,3}=3d\label{section 3:eq 1.2}\\
	&\sum_{i=1}^{q}(m_{i,2}+m_{i,3})=d\label{section 3:eq 1.3}\\
	\text{for $q+2\leq i\leq 2q+1$, }&  m_{i,2}+m_{i,3}=3d\label{section 3:eq 1.4}\\
	&\sum_{\substack{i=1\\i\neq q+1}}^{2q+1}m_{i,3}=2d\label{section 3:eq 1.5}\\
	\text{for $2q+3\leq i\leq 3q+1$, }& m_{i,3}=3d\label{section 3:eq 1.6}
\end{align}
We prove that for every $1\leq j\leq 3$ and $1\le i\leq n$, there exists $n_{i,j}$ such that $0\leq n_{i,j}\leq m_{i,j}$ and $[n_{i,j}]\in \mathcal{M}_{1}$.

From \cref{section 3:eq 1.3}, for all $1\leq i\leq q$, we have $m_{i,2}+m_{i,3}\leq d$. Thus from \cref{section 3:eq 1.2}, we have \begin{align}\label{section 3:eq 1.7}
	m_{i,1}=3d-(m_{i,2}+m_{i,3})\geq 3d-d=2d
\end{align}
Since $d\geq 2$, from \cref{section 3:eq 1.7} we have that \begin{align}\label{section 3:eq 1.17}
\text{for all $1\leq i\leq q$, }	m_{i,1}\geq 3
\end{align}
From \cref{section 3:eq 1.5}, for every $i\in\{q+2,\ldots,2q+1\}$, we have $m_{i,3}\leq 2d$. Therefore, from \cref{section 3:eq 1.4},  \begin{align}\label{section 3:eq 1.8}
\text{for every $i\in \{q+2,\ldots,2q+1\}$, }	m_{i,2}=3d-m_{i,3}\geq 3d-2d=d\geq 2
\end{align}
For every $1\leq j\leq 3$ and $i\notin D_{j}$, let $n_{i,j}=0$. Further, we take 
\begin{align}
	\text{for every $2q+3\leq i\leq 3q+1$, } n_{i,j}=3.
\end{align}
Since $\sum_{i=1}^{q}(m_{i,2}+m_{i,3})=d\geq 1$, there exists $i_{0}\in\{1,2,\ldots,q\}$ such that $m_{i_{0},2}+m_{i_{0},3}\geq 1$. Thus, either $m_{i_{0},2}\neq 0$ or $m_{i_{0},3}\neq 0$.

\textbf{Case 1}: Assume that $m_{i_{0},2}\neq 0$. Then $m_{i_{0},2}\geq 1$. In this case, we take $n_{i,2}=0$ for all $i\in \{1,2,\ldots,q\}\setminus\{i_{0}\}$ and $n_{i,3}=0$ for all $1\leq i\leq q$. Then we have 
\begin{align}
	\sum_{i=1}^{q}n_{i,2}+n_{i,3}=1
\end{align}
In view of \cref{section 3:eq 1.17}, we can take $n_{i,1}=3$ for every $i\in \{1,2,\ldots,q\}\setminus\{i_{0}\}$ and $n_{i_{0},1}=2$. Then we have 
\begin{align}
	\text{for every $1\leq i\le q$, }n_{i,1}+n_{i,2}+n_{i,3}=3
\end{align}
From \cref{section 3:eq 1.3} and \cref{section 3:eq 1.5}, we have \begin{align}\label{section 3:eq 1.9}
	\sum_{i=q+2}^{2q+1}m_{i,3}=2d-\sum_{i=1}^{q}m_{i,3}\geq 2d-d=d
\end{align}
Since $d\geq 2$, from \cref{section 3:eq 1.9}, we have $\sum_{i=q+2}^{2q+1}m_{i,3}\geq 2$.

\textbf{Subcase 1.1}: Assume that there exists a unique $i_{1}\in \{q+2,\ldots,2q+1\}$ such that  $m_{i_{1},3}\neq 0$. Then $m_{i_{1},3}\geq 2$. In this case, take $n_{i_{1},3}=2$ and $n_{i,3}=0$ for every $i\in\{q+2,\ldots,2q+1\}\setminus\{i_{1}\}$. From \cref{section 3:eq 1.8}, $m_{i_{1},2}\geq 2$. Thus we take $n_{i_{1},2}=1$. Hence $n_{i_{1},2}+n_{i_{1},3}=3$.

Since $m_{i_{1},3}\geq 2$ and $\sum_{i=q+2}^{2q+1}m_{i,3}\leq 2d$, we have 
\begin{align}\label{section 3: eq 1.10}
	\text{for every $i\in\{q+2,\ldots,2q+1\}\setminus\{i_{1}\}$, } m_{i,3}\leq 2d-2
\end{align}
Thus from \cref{section 3:eq 1.4} and \cref{section 3: eq 1.10}, for every $i\in\{q+2,\ldots,2q+1\}\setminus\{i_{1}\}$, we have \begin{align}
	m_{i,2}=3d-m_{i,3}\geq 3d-2d+2=d+2\geq 4
\end{align}
For every $i\in \{q+2,\ldots,2q+1\}\setminus\{i_{1}\}$, we take $n_{i,2}=3$. Then we have $n_{i,2}+n_{i,3}=3$ for every $i\in \{q+2,\ldots,2q+1\}\setminus\{i_{1}\}$.

\textbf{Subcase 1.2}: Assume that there exists two distinct $i_{2},i_{3}\in\{q+2,\ldots,2q+1\}$ such that $m_{i_{2},3}\neq 0$ and $m_{i_{3},3}\neq 0$. In this case, we take \begin{align}
	n_{i_{2},3}=1, n_{i_{3},3}=1 \text{ and } n_{i,3}=0 \text{ for every $i\in\{q+2,\ldots,2q+1\}\setminus\{i_{2},i_{3}\}$}
\end{align}
From \cref{section 3:eq 1.8}, $m_{i_{2},2}\geq 2$ and $m_{i_{3},2}\geq 2$. Thus, we take $n_{i_{2},2}=n_{i_{3},2}=2$. Then we have 
\begin{align}
	n_{i_{2},2}+n_{i_{2},3}&=3\label{section 3:eq 1.14}\\
	n_{i_{3},2}+n_{i_{3},3}&=3\label{section 3:eq 1.15}
\end{align}
Since $m_{i_{2},3}+m_{i_{3},3}\geq 2$, from \cref{section 3:eq 1.5}, we have 
\begin{align}\label{section 3: eq 1.11}
	\text{for every $i\in\{q+2,\ldots,2q+1\}\setminus\{i_{2},i_{3}\}$, } m_{i,3}\leq 2d-2
\end{align}
From \cref{section 3:eq 1.4} and \cref{section 3: eq 1.11}, for every $i\in\{q+2,\ldots,2q+1\}\setminus\{i_{2},i_{3}\}$, we have
\begin{align}\label{section 3:eq 1.12}
	m_{i,2}=3d-m_{i,3}\geq 3d-2d+2=d+2\geq 4
\end{align}
For every $i\in\{q+2,\ldots,2q+1\}\setminus\{i_{2},i_{3}\}$, we take $n_{i,2}=3$. Then we have
\begin{align}\label{section 3:eq 1.13}
	\text{for every $i\in\{q+2,\ldots,2q+1\}\setminus\{i_{2},i_{3}\}$, } n_{i,2}+n_{i,3}=3.
\end{align}
From \cref{section 3:eq 1.14}, \cref{section 3:eq 1.15} and \cref{section 3:eq 1.13}, 
\begin{align}\label{section 3:eq 1.16}
	\text{for every $q+2\leq i\leq 2q+1$, } n_{i,2}+n_{i,3}=3
\end{align}
\textbf{Case 2}: Assume that $m_{i_{0},3}\neq 0$. Then $m_{i_{0},3}\geq 1$. In this case, we take,\begin{align}\label{section 4:specia eq 1.1.1}
	\text{for every $i\in\{1,2,\ldots,q\}\setminus\{i_{0}\}$, } n_{i,3}=0 \text{ and } n_{i_{0},3}=1. 
\end{align}
Further, we take $n_{i,2}=0$ for every $i\in\{1,2,\ldots,q\}$. Then, we have
\begin{align}\label{section 3: eq 1.23}
	\sum_{i=1}^{q}(n_{i,2}+n_{i,3})=1
\end{align}
In view of \cref{section 3:eq 1.17}, we take \begin{align*}
\text{for every $i\in\{1,2,\ldots,q\}\setminus\{i_{0}\}$,}	n_{i,1}=3  \text{ and } n_{i_{0},1}=2.
\end{align*} Then, we have 
\begin{align}\label{section 3:eq 1.18}
	\text{for every $1\leq i\leq q$, } n_{i,1}+n_{i,2}+n_{i,3}=3
\end{align}
From \cref{section 3:eq 1.3} and \cref{section 3:eq 1.5}, we have 
\begin{align}\label{section 3:eq 1.19}
	\sum_{i=q+2}^{2q+1}m_{i,3}\geq d
\end{align}
Since $d\geq 2$, there exists $i_{4}\in\{q+2,\ldots,2q+1\}$ such that $m_{i_{4},3}\geq 1$. Thus, we choose $n_{i_{4},3}=1$ and $n_{i,3}=0$ for every $i\in\{q+2,\ldots,2q+1\}\setminus\{i_{4}\}$. Thus, we have 
\begin{align}\label{section 3: eq 1.20}
	\sum_{\substack{i=1\\i\neq q+1}}^{2q+1}n_{i,3}=2
\end{align}
Since $m_{i_{0},3}\geq 1$ and $i_{0}\notin \{q+2,\ldots,2q+1\}$, using \cref{section 3:eq 1.5}, we have
\begin{align}\label{section 3:eq 1.22}
	\sum_{i=q+2}^{2q+1}m_{i,3}\leq 2d-1
\end{align}
Thus, for every $q+2\leq i\leq 2q+1$, we have $m_{i,3}\leq 2d-1$. Hence, from \cref{section 3:eq 1.3}, we get 
\begin{align}\label{section 3: eq 1.22}
	m_{i,2}=3d-m_{i,3}\geq 3d-2d+1=d+1\geq 3
\end{align}
Thus we choose $n_{i_{4},2}=2$ and for every $i\in\{q+2,\ldots,2q+1\}\setminus\{i_{4}\}$, $n_{i,2}=3$. Thus, we have
\begin{align}\label{section 3:eq 1.21}
	\text{for every $q+2\leq i\leq 2q+1$, }n_{i,2}+n_{i,3}=3
\end{align}
\end{proof}
\begin{lemma}\label{section 4: realization as section}
For every  $A\in \mathcal{M}_{1}$, there exists $s\in H^{0}(X(v),\mathcal{L}(n\omega_{3}))^{T}$ such that $\psi^{*}(s)=\pm X_{A}$.
\end{lemma}
\begin{proof}
Let $A=[n_{i,j}]\in\mathcal{M}_{1}$. Then $X_{A}=\prod_{j=1}^{3}\prod_{i\in D_{j}}X_{\gamma_{i,j}}^{n_{i,j}}$. Further, in view of \cref{section 4: remark 1}, we have 
\begin{align}
	\text{for every $i\in K_{1}$, }&n_{i,1}+n_{i,2}+n_{i,3}=3\label{section 3:eq 1.23}\\
	&\sum_{i\in K_{1}}(n_{i,2}+n_{i,3})=1\label{section 3: eq 1.24}\\
	\text{for every $i\in K_{2}$, }&n_{i,2}+n_{i,3}=3\label{section 3: eq 1.25}\\
	&\sum_{i\in K_{1}\sqcup K_{2}}n_{i,3}=2\label{section 3: eq 1.26}\\
	\text{for every $i\in K_{3}$, }&n_{i,3}=3\label{section 3: eq 1.27}
\end{align}
In view of \cref{section 3: eq 1.24} exactly one of the following two cases hold.

\textbf{Case 1:} Let $n_{i_{1},2}=1$ for some $i_{1}\in K_{1}$. Then from \cref{section 3:eq 1.23} and \cref{section 3: eq 1.24}, $n_{i_{1},1}=2$. 

Let \begin{align*}
	\{a_{1},a_{2},\ldots,a_{q-1}\}:=\{i\in K_{1}:i\neq i_{1}\}\uparrow
\end{align*}
From \cref{section 3: eq 1.24}, we have $\sum_{i\in K_{1}}n_{i,3}=0$. Then from \cref{section 3: eq 1.26}, we have $\sum_{i\in K_{2}}n_{i,3}=2$.

\textbf{Subcase 1.1}: Assume that $n_{i_{2},3}=2$ for some $i_{2}\in K_{2}$. Then from \cref{section 3: eq 1.25}, we have $n_{i_{2},2}=1$.
Let \begin{align*}
	\{b_{1},b_{2},\ldots,b_{q-1}\}:=\{i\in K_{2}:i\neq i_{2}\}\uparrow
\end{align*}
Then using the identification \cref{section 4:psi1} and evaluating the $3\times 3$ minors, we can see the following:
\begin{enumerate}
	\item for every $1\leq i\leq q-1$, $\psi^{*}(p_{a_{i},b_{i},2q+2+i})=\pm X_{\gamma_{a_{i},1}}X_{\gamma_{b_{i},2}}X_{\gamma_{2q+2+i,3}}$
	\item $\psi^{*}(p_{i_{1},i_{2},2q+2})=\pm X_{\gamma_{i_{1},1}}X_{\gamma_{i_{2},3}}$
	\item $\psi^{*}(p_{i_{1},q+1,3q+2})=\pm X_{\gamma_{i_{1},2}}$
	\item $\psi^{*}(p_{q+1,i_{2},3q+2})=\pm X_{\gamma_{i_{2},2}}$
\end{enumerate}
Define
\begin{align*}
	s_{A}:=(\prod_{i=1}^{q-1}p^{3}_{a_{i},b_{i},2q+2+i})p^{2}_{i_{1},i_{2},2q+2}p_{i_{1},q+1,3q+2}p_{q+1,i_{2},3q+2}p_{v}.
\end{align*}
Then we can see $\psi^{*}(s_{A})=\pm X_{A}$.

\textbf{Subcase 1.2}: Assume that $n_{i_{3},3}=1$ and $n_{i_{4},3}=1$ for two distinct $i_{3},i_{4}\in K_{2}$. Then from \cref{section 3: eq 1.25}, we have $n_{i_{3},2}=2$ and $n_{i_{4},2}=2$.
Let \begin{align*}
	\{c_{1},c_{2},\ldots,c_{q-2}\}:=\{i\in K_{2}:i\neq i_{3},i_{4}\}\uparrow
\end{align*}
We can see the following:
\begin{enumerate}
	\item for every $1\leq i\leq q-2$, $\psi^{*}(p_{a_{i},c_{i},2q+2+i})=\pm X_{\gamma_{a_{i},1}}X_{\gamma_{c_{i},2}}X_{\gamma_{2q+2+i,3}}$
	\item $\psi^{*}(p_{i_{1},i_{3},3q+1})=\pm X_{\gamma_{i_{1},1}}X_{\gamma_{i_{3},2}}X_{\gamma_{3q+1,3}}$
	\item $\psi^{*}(p_{a_{q-1},i_{4},3q+1})=\pm X_{\gamma_{a_{q-1},1}}X_{\gamma_{i_{4},2}}X_{\gamma_{3q+1,3}}$
	\item $\psi^{*}(p_{a_{q-1},i_{4},3q+2})=\pm X_{\gamma_{a_{q-1},1}}X_{\gamma_{i_{4},2}}$
	\item  $\psi^{*}(p_{a_{q-1},i_{4},2q+2})=\pm X_{\gamma_{a_{q-1},1}}X_{\gamma_{i_{4},3}}$
	\item $\psi^{*}(p_{i_{1},q+1,3q+2})=\pm X_{\gamma_{i_{1},2}}$
	\item $\psi^{*}(p_{q+1,i_{3},2q+2})=\pm X_{\gamma_{i_{3},3}}$
\end{enumerate}
Define
\begin{align*}
s_{A}:=(\prod_{i=1}^{q-2}p^{3}_{a_{i},c_{i},2q+2+i})(p^{2}_{i_{1},i_{3},3q+1})p_{a_{q-1},i_{4},3q+1}p_{a_{q-1},i_{4},3q+2}p_{a_{q-1},i_{4},2q+2}p_{i_{1},q+1,3q+2}p_{q+1,i_{3},2q+2}p_{v}.
\end{align*}
Then we have $\psi^{*}(s_A)=\pm X_{A}$.

\textbf{Case 2}: Let $n_{i_{5},3}=1$ for some $i_{5}\in K_{1}$. Then \cref{section 3:eq 1.23} and \cref{section 3: eq 1.24}, we have $n_{i_{5},1}=2$. Further, we have $\sum_{i\in K_{2}}n_{i,3}=1$. Let $i_{6}\in K_{2}$ be such that $n_{i_{6},3}=1$.
Let 
\begin{align*}
	\{d_{1},\ldots,d_{q-1}\}:=\{i\in K_{1}:i\neq i_{5}\}\uparrow
\end{align*}
\begin{align*}
	\{e_{1},\ldots,e_{q-1}\}:=\{i\in K_{2}:i\neq i_{6}\}\uparrow
\end{align*}
Then we can see the following:
\begin{enumerate}
	\item for every $1\leq i\leq q-1$, $\psi^{*}(p_{d_{i},e_{i},2q+2+i})=\pm X_{\gamma_{d_{i},1}}X_{\gamma_{e_{i},2}}X_{\gamma_{2q+2+i,3}}$
	\item $\psi^{*}(p_{i_{5},i_{6},3q+2})=\pm X_{\gamma_{i_{5},1}}X_{\gamma_{i_{6},2}}$
	\item $\psi^{*}(p_{i_{5},q+1,2q+2})=\pm X_{\gamma_{i_{5},3}}$
	\item $\psi^{*}(p_{q+1,i_{6},2q+2})=\pm X_{\gamma_{i_{6},3}}$
\end{enumerate}
Define
\begin{align*}
	s_{A}:=(\prod_{i=1}^{q-1}p^{3}_{d_{i},e_{i},2q+2+i})p^{2}_{i_{5},i_{6},3q+2}p_{i_{5},q+1,2q+2}p_{q+1,i_{6},2q+2}p_{v}.
\end{align*}
Then we have $\psi^{*}(s_{A})=\pm X_{A}$.

{\it $T$-invariance of $s_{A}$}: Since $T$-weight of $\psi^{*}(s_{A})$ is $-\sum_{j=1}^{3}\sum_{i\in D_{j}}n_{i,j}\gamma_{i,j}$. From \cref{remark 1.2}, $T$-weight $\delta_{A}$ of $s_{A}$ is 
\begin{align}
	\delta_{A}=-\sum_{j=1}^{3}\sum_{i\in D_{j}}n_{i,j}\gamma_{i,j}-v(n\omega_{3})
\end{align}
Now using \cref{section 4:computation 1}, \cref{section 4:computation 2}, and \cref{section 3:eq 1.23} to \cref{section 3: eq 1.27}, we have $\langle\delta_{A},\lambda_{s}\rangle=0$ for all $1\leq s\leq n-1$. Thus $s_{A}$ is $T$-invariant.
\end{proof}
For every $d\in \mathbb{Z}_{\geq 0}$, let $R_{2}^{(d)}:=H^{0}(X(v),\mathcal{L}(dn\omega_{3}))^{T}$. Define $R_{2}:=\oplus_{d=0}^{\infty}R_{2}^{(d)}$.

For a monomial $F=\prod_{j=1}^{3}\prod_{i\in D_{j}}X_{\gamma_{i,j}}^{m_{i,j}}$, we define a matrix $A_{F}=[a_{i,j}]\in M(v)$ such that 
	\begin{align}
	a_{i,j}&:=\begin{dcases}
		m_{i,j}&\text{for $1\leq j\leq 3$, and $i\in D_{j}$}\\
		0&\text{otherwise}
	\end{dcases}
\end{align}	
Note that $X_{A_{F}}=F$ (see \cref{section 4:def XA}).
\begin{lemma}\label{R1 generation:Ring}
	$R_{2}$ is generated by $R_{2}^{(1)}$ as $\mathbb{C}$-algebra.
\end{lemma}
\begin{proof}
	Let $d\in \mathbb{N}$ and $s\in R_{2}^{(d)}$. 
	
	Let $\psi^{*}(s)=\sum_{l=1}^{m}c_{l}F_{l}$, where $c_{l}\in \mathbb{C}$ and $F_{l}$ is a monomial in $X_{\gamma_{i,j}}$'s ($1\leq j\leq 3$, $i\in D_{j}$). For every $1\leq l\leq m$, let $F_{l}=\prod_{j=1}^{3}\prod_{i\in D_{j}}X_{\gamma_{i,j}}^{m_{i,j}(l)}$. Since $s$ is $T$-invariant, from \cref{weight of res of invariant section}, $T$-weight of $\psi^{*}(s)$ is $v(dn\omega_{3})$. Thus, we have
	\begin{align}
		-\sum_{j=1}^{3}\sum_{i\in D_{j}}m_{i,j}(l)\gamma_{i,j}=v(dn\omega_{3})
	\end{align}
Taking the pairing with $\lambda_{s}$ for $1\leq s\leq n-1$ and using \cref{section 4:computation 1} and \cref{section 4:computation 2}, we get
\begin{align}
	\text{for $1\leq s\leq q$, }&\sum_{i=1}^{s}(m_{i,1}(l)+m_{i,2}(l)+m_{i,3}(l))=3sd\label{section 4:special eq 1.1.3}\\
	\text{for $s=q+1$, }&\sum_{i=1}^{q}(m_{i,2}(l)+m_{i,3}(l))=d\label{section 4:special eq 1.1.4}\\
	\text{for $q+2\leq s\leq 2q+1$, }&\sum_{\substack{i=1\\i\neq q+1}}^{s}(m_{i,2}(l)+m_{i,3}(l))=d(3s-3q-2)\label{section 4:special eq 1.1.5}\\
	\text{for $s=2q+2$, }&\sum_{\substack{i=1\\i\neq q+1}}^{2q+1}m_{i,3}(l)=2d\label{section 4:special eq 1.1.6}\\
	\text{for $2q+3\leq s\leq 3q+1$, }&\sum_{\substack{i=1\\i\neq q+1,2q+2}}^{s}m_{i,3}(l)=d(3s-6q-4)\label{section 4:special eq 1.1.7}
\end{align}
Then the system of equations \cref{section 4:special eq 1.1.3} to \cref{section 4:special eq 1.1.7} and subtracting the equation for $s$ from that of $s+1$ for all $s\in\{1,2,\ldots,n-1\}\setminus\{q,2q+1\}$, we get the following system of equations:
\begin{align*}
	\text{for every $1\leq i\leq q$, }&m_{i,1}(l)+m_{i,2}(l)+m_{i,3}(l)=3d\\
	&\sum_{i=1}^{q}(m_{i,2}(l)+m_{i,3}(l))=d\\
	\text{for every $q+2\leq i\leq 2q+1$, }&m_{i,2}(l)+m_{i,3}(l)=3d\\
	&\sum_{\substack{i=1\\i\neq q+1}}^{2q+1}m_{i,3}(l)=2d\\
	\text{for every $2q+3\leq i\leq 3q+1$, }&m_{i,3}(l)=3d
\end{align*}
Then for every $1\leq l\leq m$, we have $A_{F_{l}}\in \mathcal{M}_{d}$. Further, $X_{A_{F_{l}}}=F_{l}$. From \cref{R1 generation: case 2}, $A_{F_{l}}=\sum_{k=1}^{d}A_{F_{l}}(k)$, where $A_{F_{l}}(k)\in \mathcal{M}_{1}$ for every $1\leq k\leq d$.

Thus, we have $F_{l}=\prod_{k=1}^{d}X_{A_{F_{l}}(k)}$.
From \cref{section 4: realization as section}, for every $1\leq k\leq d$, $X_{A_{F_{l}}(k)}\in \psi^{*}(R_{2}^{(1)})$. Therefore, $F_{l}=\psi^{*}(s_{l})$ for some $s_{l}\in Sym^{d}(R_{2}^{(1)})$. Hence, $\psi^{*}(s)=\psi^{*}(\sum_{l=1}^{m}c_{l}s_{l})$. Since $\psi$ is a dominant morphism, $\psi^{*}$ is injective. Thus, we have $s=\sum_{l=1}^{m}c_{l}s_{l}$. Hence, $s\in Sym^{d}(R_{2}^{(1)})$.
\end{proof}
\begin{corollary}\label{section 4:cor 1}
	$R_{2}$ is generated by $\{s_{A}: A\in \mathcal{M}_{1}\}$ as $\mathbb{C}$-algebra.
\end{corollary}
\begin{proof}
	Proof follows from the proof of \cref{R1 generation:Ring}.
\end{proof}
\begin{theorem}\label{main result 2}
	The GIT quotient $\GmodX{T}{(X(v))}{\mathcal{L}(n\omega_{3})}$ is projectively normal with respect to the descent of the very ample line bundle $\mathcal{L}(n\omega_{3})$.
\end{theorem}
\begin{proof}
	We have $\GmodX{T}{(X(v))}{\mathcal{L}(n\omega_{3})}=\mathrm{Proj}(R_{2})$. Since $X(v)$ is normal, the quotient $\GmodX{T}{(X(v))}{\mathcal{L}(n\omega_{3})}$ is normal. Hence, the proof follows from  \cref{R1 generation:Ring} and \cite[Ex. 5.14]{Har}.
\end{proof}
\subsection{Description of semistable locus} In this section, we find a description of the semistable locus $X(v)^{ss}_{T}(\mathcal{L}(n\omega_3))$ using the set of generators of the ring of $T$-invariants obtained in \cref{section 4:cor 1}.
\begin{theorem}\label{section 4:semistable locus}
	Let $u\in U_{v}$. Then $uvP/P\in X(v)^{ss}_{T}(\mathcal{L}(n\omega_{3}))$ if and only if $u$ satisfies the following conditions:
	\begin{enumerate}[label=(\alph*)]
		\item $X_{\gamma_{i,1}}(u)\neq 0$ for all $i\in K_{1}$
		\item $X_{\gamma_{i,2}}(u)\neq 0$ for all $i\in K_{2}$
		\item $X_{\gamma_{i,3}}(u)\neq 0$ for all $i\in K_{3}$
		\item $X_{\gamma_{i,j}}(u)\neq 0$ for some $(i,j)\in K_{1}\times\{2,3\}$
		\item  $X_{\gamma_{i,3}}(u)\neq 0$ for some $i\in K_{2}$.
	\end{enumerate}
\end{theorem}
\begin{proof}
	$(:\Rightarrow)$ Let $x=uvP/P$. Since $x\in X(v)^{ss}_{T}(\mathcal{L}(n\omega_{3}))$, from \cref{section 4:cor 1}, there exists $A=[m_{i,j}]\in\mathcal{M}_{1}$ such that $s_{A}(x)\neq 0$.
	Since $\psi^{*}(s_{A})=\pm X_{A}$, we have 
	\begin{align}\label{section 4: evaluation 1}
		s_{A}(x)=\pm X_{A}(u)=\pm\prod_{j=1}^{3}\prod_{i\in D_{j}}(X_{\gamma_{i,j}}(u))^{m_{i,j}}\neq 0
	\end{align}
	
	Then from \cref{monoid def 2}, 
	\begin{align}
		\text{ for $i\in K_{1}$, } &  m_{i,1}+m_{i,2}+m_{i,3}=3\label{locus:eq 1.1}\\
		&\sum_{i\in K_{1}}(m_{i,2}+m_{i,3})=1\label{locus:eq 1.2}\\
		\text{for $i\in K_{2}$, }&  m_{i,2}+m_{i,3}=3\label{locus:eq 1.3}\\
		&\sum_{i\in K_{1}\sqcup K_{2}}m_{i,3}=2\label{locus:eq 1.4}\\
		\text{for $i\in K_{3}$, }& m_{i,3}=3\label{locus:eq 1.5}
	\end{align}
	From \cref{locus:eq 1.2}, for all $i\in K_{1}$, we have $m_{i,2}+m_{i,3}\leq 1$. Therefore, from \cref{locus:eq 1.1}, for all $i\in K_{1}$, we have 
	\begin{align}
		m_{i,1}=3-(m_{i,2}+m_{i,3})\geq 3-1=2
	\end{align}
	Thus from \cref{section 4: evaluation 1}, $X_{\gamma_{i,1}}(u)\neq 0$ for all $i\in K_{1}$. This implies $(a)$.
	
	From \cref{locus:eq 1.3} and \cref{locus:eq 1.4}, for all $i\in K_{2}$, we have
	\begin{align}
		m_{i,2}=3-m_{i,3}\geq 3-2=1
	\end{align}
	Hence from \cref{section 4: evaluation 1}, for all $i\in K_{2}$, we have $X_{\gamma_{i,2}}(u)\neq 0$. This implies $(b)$.
	
	From \cref{locus:eq 1.5} and \cref{section 4: evaluation 1}, for all $i\in K_{3}$, $X_{\gamma_{i,3}}(u)\neq 0$. This proves $(c)$.
	
	From \cref{locus:eq 1.2}, we have $m_{i,j}\geq 1$ for some $i\in K_{1}$ and $j\in\{2,3\}$. Thus from \cref{section 4: evaluation 1}, $(d)$ follows.
	
		From \ref{locus:eq 1.2}, we have  $\sum_{i\in K_{1}}m_{i,3}\leq 1$. Then from \cref{locus:eq 1.4}, we have 
	\begin{align}
		\sum_{i\in K_{2}}m_{i,3}=2-\sum_{i\in K_{1}}m_{i,3}\geq 2-1=1
	\end{align}
	Now from \cref{section 4: evaluation 1}, we have $X_{\gamma_{i,3}}(u)\neq 0$ for some $i\in K_{2}$. This proves $(e)$.	
	
	$(\Leftarrow:)$ Conversely, assume that $u$ satisfies the conditions $(a)-(e)$ of the Theorem. From condition $(e)$ there exists $i_{1}\in K_{2}$ such that $X_{\gamma_{i_{1},3}}(u)\neq 0$.
		
	In view of condition $(d)$, there exists $(i_{0},j_{0})\in K_{1}\times\{2,3\}$ such that $X_{\gamma_{i_{0},j_{0}}}(u)\neq 0$. 
	
	\textbf{Case 1}: Assume that $j_{0}=2$. Then consider the monomial \begin{align}
		G_{1}=(\prod_{i\in K_{1}\setminus\{i_{0}\}}X_{\gamma_{i,1}}^{3})X_{\gamma_{i_{0},1}}^{2}(\prod_{i\in K_{2}\setminus\{i_{1}\}}X_{\gamma_{i,2}}^{3})X_{\gamma_{i_{0},2}}X_{\gamma_{i_{1},2}}(\prod_{i\in K_{3}}X_{\gamma_{i,3}}^{3})X_{\gamma_{i_{1},3}}^{2}
	\end{align}
	
	\textbf{Case 2}: Assume that $j_{0}=3$.
	Then consider the monomial
	\begin{align}
		G_{2}=(\prod_{i\in K_{1}\setminus\{i_{0}\}}X_{\gamma_{i,1}}^{3})X_{\gamma_{i_{0},1}}^{2}(\prod_{i\in K_{2}\setminus\{i_{1}\}}X_{\gamma_{i,2}}^{3})X_{\gamma_{i_{1},2}}^{2}(\prod_{i\in K_{3}}X_{\gamma_{i,3}}^{3})X_{\gamma_{i_{0},3}}X_{\gamma_{i_{1},3}}
	\end{align}
In both cases, we have $A_{G_i}\in \mathcal{M}_1$ for $i=1,2$. From \cref{section 4: realization as section}, we have $\psi^{*}(s_{A_{G_{i}}})=\pm X_{A_{G_i}}=\pm G_{i}$ for $i=1,2$. Now, using the given conditions, we have $s_{A_{G_{i}}}(x)=\pm G_{i}(u)\neq 0$. Since $s_{A_{G_i}}$ is a $T$-invariant section, $x$ is a semistable point.
\end{proof}
\section{The quotient for $(n,3)\neq 1$}\label{Section 5} In this section, we prove the GIT quotient $\GmodX{T}{X(w_{3,n})}{\mathcal{L}(\frac{n}{3}\omega_{3})}$ is a point, when $n\equiv 0 \pmod{3}$.

Fix $q\in\mathbb{N}$ with $q\geq 2$ and let $n=3q$. Let $G=PSL(n,\mathbb{C})$. From \cite[Lemma 2.7]{sskannan}, a reduced expression of $w_{3,n}$ is given by 
\begin{align}
	w_{3,n}=(s_{q-1}\cdots s_{1})(s_{2q-1}\cdots s_{2})(s_{3q-1}\cdots s_{3})
\end{align}
From \cite[Theorem 3.10]{Kumar}, $\frac{n}{3}$ is the smallest power of $\mathcal{L}(\omega_{3})$ that descends to the GIT quotient $X(w_{3,n})$ with respect to the $T$-linearized line bundle $\mathcal{L}(\frac{n}{3}\omega_{3})$. 

In one line notation, $w_{3,n}=(q,2q,3q)$. In view of \cite[Lemma 3.1]{APJ}, $s_{d}=\prod_{j=1}^{q}p_{j,q+j,2q+j}^{d}$ is the only $T$-invariant standard monomial of degree $\frac{dn}{3}$. Thus, \begin{align}\label{section 5:special eq 1.1}
	H^{0}(X(w_{3,n}),\mathcal{L}(\frac{dn}{3}\omega_{3}))^{T}=\mathbb{C}\cdot s_{d}
\end{align}
\begin{theorem}\label{main result 3}
	The quotient $\GmodX{T}{X(w_{3,n})}{\mathcal{L}(\frac{n}{3}\omega_{3})}$ is a point. 
\end{theorem}
\begin{proof} Let $R_{3}=\oplus_{d=0}^{\infty}H^{0}(X(w_{3,n}),\mathcal{L}(\frac{dn}{3}\omega_{3}))^{T}$. Then, $\GmodX{T}{X(w_{3,n})}{\mathcal{L}(\frac{n}{3}\omega_{3})}=\mathrm{Proj}(R_{3})$. From \cref{section 5:special eq 1.1}, $R_{3}$ is the polynomial ring $\mathbb{C}[s_{1}]$. Thus $\mathrm{Proj}(R_{3})$ is a point.
\end{proof}
\section*{Acknowledgements}
I would like to thank Prof. S. Senthamarai Kannan for suggesting the problem and for his valuable comments on the manuscript. I would also like to thank the Chennai Mathematical Institute and the Infosys Science Foundation for financial support.


		
\end{document}